\documentclass[10pt]{amsart}
\usepackage{color}
\usepackage{amssymb}
\usepackage[colorlinks,citecolor=blue,linkcolor=blue,urlcolor=blue]{hyperref}
\usepackage{soul}
\definecolor{c20}{rgb}{0.,0.7,0.}
\definecolor{c30}{rgb}{0.,0.,1.}
\definecolor{c40}{rgb}{1,0.1,0.7}
\definecolor{c50}{rgb}{1,0,0}
\definecolor{c60}{rgb}{1,0.9,0.1}

\newcommand{\xf}[1]{{\textcolor{black}{#1}}}
\newcommand{\xp}[1]{{\textcolor{red}{#1}}}
\newcommand{\lp}[1]{{\textcolor{black}{#1}}}
\newcommand{\lj}[1]{{\textcolor{black}{#1}}}

\usepackage[style=ieee, 
citestyle=numeric-comp,
sorting=none]{biblatex}
\newcommand{\kb}[1]{\boldsymbol{#1}}
\newcommand{\vk}[1]{\kb{#1}}

\newcommand{\abs}[1]{\left\lvert #1 \right\rvert}

\newcommand{\norm}[1]{\lVert #1 \rVert}

\newcommand{\E}[1]{\mathbb{E}\left(#1\right)}

\def\EE{\mathbb{E}}

\newcommand{\pk}[1]{\mathbb{P} \left\{ #1 \right\} }
\def\pp{\mathbb{P}}

\newcommand{\R}{\mathbb{R}}

\newcommand{\N}{\mathbb{N}}

\newtheorem{definition}{Definition}[section]

\newcommand{\BQN}{\begin{eqnarray}}
\newcommand{\EQN}{\end{eqnarray}}
\newcommand{\BQNY}{\begin{eqnarray*}}
\newcommand{\EQNY}{\end{eqnarray*}}

\newcommand{\BS}{\begin{sat}}
\newcommand{\ES}{\end{sat}}
\newcommand{\BT}{\begin{theo}}
\newcommand{\ET}{\end{theo}}
\newcommand{\BK}{\begin{korr}}
\newcommand{\EK}{\end{korr}}

\newcommand{\BD}{\begin{de}}
\newcommand{\ED}{\end{de}}

\newcommand{\BIT}{\begin{itemize}}
\newcommand{\EIT}{\end{itemize}}
\newcommand{\BDI}{\begin{description}}
\newcommand{\EDI}{\end{description}}

\newcommand{\BRM}{\begin{remarks}}
\newcommand{\ERM}{\end{remarks}}

\newcommand{\BEL}{\begin{lem}}
\newcommand{\EEL}{\end{lem}}

\newtheorem{theo}{Theorem}[section]
\newtheorem{sat}[theo]{Proposition}
\newtheorem{de}[theo]{Definition}
\newtheorem{lem}[theo]{Lemma}

\newtheorem{example}[theo]{Example}
\newtheorem{korr}[theo]{Corollary}
\newtheorem{remark}[theo]{Remark}
\newtheorem{remarks}[theo]{Remarks}

\newtheorem{assump}[theo]{Assumption}

\newcommand{\COM}[1]{}

\newcommand{\QED}{\hfill $\Box$}

\def\vp{\varepsilon}

\def\IF{\infty}

\date{}

\def\LT{\left}
\def\RT{\right}

\def\vn{\varepsilon}

\def\NN{\mathcal{N}}
 
\def\whT{\widehat{\mathcal T}}
\def\whB{\widehat{\vk \lambda}}
\def\whK{\widehat K}
 \def\whO {\widehat{\vk \Omega}}
 \def\kan{\kappa_n}

\begin{document}

\title[] 
{Posterior concentration for Poisson BCART models}

 \author{Lanpeng Ji}
\address{Lanpeng Ji, School of Mathematics, University of Leeds, Woodhouse Lane, Leeds LS2 9JT, United Kingdom
}
\email{l.ji@leeds.ac.uk}

 \author{Xiaofan Peng}
\address{Xiaofan Peng, School of Mathematical Sciences, University of Electronic Science and Technology of China, Chengdu 611731, People's Republic of China
}
\email{xfpeng@uestc.edu.cn}

\bigskip

\date{\today}
 \maketitle

{\bf Abstract:}  The testing-and-sieve approach is a fundamental tool for establishing posterior concentration \lj{rates in Bayesian classification and regression trees (BCART) and Bayesian additive regression trees (BART) models}. For Gaussian models, posterior concentration under the empirical $L_2$ semimetric can be established via suitable test functions, making this semimetric particularly appealing. For other models, including generalized exponential-family models, existing results are typically formulated in terms of Hellinger-type semimetrics, which are difficult to be translated into more intuitive loss functions without strong boundedness assumptions. In this paper, we study Poisson BCART models and show that the empirical $L_1$ semimetric admits suitable test functions for posterior concentration analysis. We establish sufficient conditions for posterior concentration in both fixed-design and random-design settings. For the random-design setting, we introduce and apply novel notions of isomorphic tree partitions and asymptotic $k$-$d$ tree partitions, which may be of independent interest and provide new insights into the posterior theory of tree-based Bayesian methods.

\medskip

{\bf Key Words:} Poisson  BCART; posterior concentration; isomorphic tree  partitions; asymptotic $k$-$d$ tree partitions; random-design.


\section{Introduction}

Bayesian classification and regression tree (BCART)  and Bayesian additive regression trees (BART)  have been a powerful machine learning method since their introduction in \cite{chipman1998bayesian, denison1998bayesian} and \cite{chipman2010bart},  respectively.  The classical Gaussian BCART and BART models and their extensions have an impressive record of empirical success in many areas of applications; see, e.g., \cite{murray2021log, linero2017review, hill2020bayesian, prado2021bayesian, hahn2020bayesian,saha2023theory} and references therein. 
Despite the substantial empirical success of BCART and BART, their frequentist assessment on the posterior concentration (or posterior contraction)  theory was developed much later. 
Posterior concentration refers to the asymptotic accumulation of posterior probability mass in shrinking neighborhoods of the true parameter value as the sample size increases; see, e.g., \cite{ghosal2017fundamentals, castillo2024bayesian}. 
Posterior concentration theory is interesting for Bayesian tree models because it provides a frequentist explanation for their strong empirical performance, showing that its posterior can recover a complex regression surface at nearly the best possible statistical rate. It also clarifies how priors prevent overfitting: good tree priors balance sufficient support for accurate approximations against strong penalties on large trees and irrelevant variables.

An important precursor to the general concentration theory for BCART and BART is the work of \cite{van2017bayesian} on Bayesian dyadic trees and regression histograms. They considered one-dimensional fixed-design Gaussian regression when the true regression function is piecewise constant with an unknown number and unknown locations of jumps. Their prior consists of a complexity prior on the number of partition cells, a prior on equal-sized or balanced interval partitions, and Gaussian priors on the corresponding step heights. A near-minimax posterior concentration rate is obtained under some mild conditions. 
The first general posterior concentration results for Bayesian trees seem  to have appeared simultaneously in two contributions \cite{rovckova2020posterior, lineroYang2018bayesian}. These two papers shared the objective of establishing near-minimax posterior concentration for Bayesian trees, but they considered different tree constructions and used substantially different approximation arguments. Specifically, \cite{rovckova2020posterior} studied a fixed-design Gaussian nonparametric regression with the true unknown regression function 
involving only  a small fraction of potential covariates. Their first result shows that, with suitable regularization priors (including a spike-and-tree prior), both BCART and BART achieve a near-minimax rate when approximating a single $\alpha$-H\"older continuous true function with $\alpha\in(0,1]$. They also showed a similar result  when approximating an aggregate of a number of $\alpha$-H\"older continuous functions. 
In contrast, \cite{lineroYang2018bayesian} introduced soft BART for smoother $\alpha$-H\"older function estimation with $\alpha>1$.  A fractional posterior concentration result was first proved, reducing the need for global sieve and testing conditions,  the corresponding result  for the ordinary posterior concentration was derived under stronger assumptions.

The tree priors used in these first concentration results did not coincide exactly with the branching process prior implemented in standard BCART and BART \cite{chipman1998bayesian, chipman2010bart}. This issue was addressed  in \cite{rovckova2019theory} where the authors studied the BART tree-generating process as a heterogeneous Galton-Watson branching process and analysed the tail probability of the total number of tree terminal nodes. Their work showed that the usual polynomial depth-dependent splitting probability does not automatically provide the tree-size tail required by standard posterior concentration theorems. They therefore proposed a simple modification in which the splitting probability decreases exponentially with node depth. This proposal was then adapted in most of the subsequence theoretical contributions; see e.g., \cite{jeong2023art, saha2023theory}. In \cite{jeong2023art}, Jeong and Ro$\check{\text{c}}$kov$\acute{\text{a}}$ substantially extended BART concentration theory beyond globally homogeneous and isotropic regression functions, namely the true regression function is sparse and piecewise heterogeneous anisotropic H\"older. They developed anisotropic $k$-$d$ tree approximations and showed that BART  achieves a near-minimax rate. For fixed-design models, the observed deterministic covariates form the set of candidate splits, whereas for random-design models, the candidate splits instead come from a deterministic grid independent of the observations.



Subsequent work expanded the concentration theory beyond standard Gaussian mean regression.
 Saha \cite{saha2023theory} developed a general concentration theory for generalized BART models in which the conditional response distribution belongs to an exponential family. 
 It 
considered the target function classes beyond H\"{o}lder-smooth functions to monotone and axis-aligned step functions. Under technical regularity conditions, 
the posterior contracts at a near-minimax rate.
Linero \cite{linero2025generalized} considered generalized BART models with non-conjugacy.  It  mainly provided a general computational method for sampling from BART posteriors beyond the conditionally conjugate setting and thereby motivated the development of concentration theory for these broader models under random-design assumption. It is noted that although the above two contributions discussed concentration results for generalized BART models with a Hellinger-type metric, they can not cover the simple Poisson model discussed in this paper due to their imposed technical assumptions. 
Further established BART posterior concentration results include \cite{linero2022bayesian} for survival analysis and  
\cite{orlandi2021density}
for density regression. 

Although the details differ, most posterior concentration proofs for BCART and BART follow the general Bayesian nonparametric testing-and-sieve framework; see, e.g., \cite{rovckova2020posterior, jeong2023art}.
The Hellinger metric and its averaged version allow for the construction of desirable test functions, regardless of the specified model formulation; see \cite{lecam1973convergence, birge1983robust}. However, using Hellinger metric is usually unsatisfactory for most models, including Gaussian and Poisson-type, because it is not directly related to a more intuitive (semi)metric of the parameters without imposing strong boundedness conditions, see \cite{ghosal2007convergence, linero2025generalized}. To address this issue, there have been efforts in constructing  direct local and global tests relative to the $L_p$-type of semimetrics for Gaussian and   counting models in the non-BART literature. We refer to \cite{birge2006model} for a Gaussian model with a known true variance and \cite{ghosal2017fundamentals, naulet2018some, jeong2025l2} for a Gaussian model with an unknown true variance, and \cite{donnet2017posterior, giordano2026nonparametric} for  counting models. 


Although BCART and BART for counting data have been discussed in, e.g.,   \cite{murray2021log, lamprinakou2023bart, zhang2024bayesian, hashorva2026poisson}, corresponding concentration results in a simple form have not previously been established for popular prior distributions with unbounded support (e.g., gamma).  This paper aims to provide this result for the Poisson BCART. It is worth noting that  the main technical difficulties for BCART and BART concentration are essentially the same and so, to keep the paper concise, we only focus on BCART. We derive concentration results \lj{with} an empirical $L_1$ semimetric for both fixed-design and random-design models, under different spaces of  approximating tree functions and corresponding prior assumptions.  To this end, we follow the testing-and-sieve framework. We first prove a key result on the existence of desirable test functions for the $L_1$ semimetric, inspired by \cite{giordano2026nonparametric}. For the fixed-design model, we apply the classical branching-process prior implemented in standard BCART and BART \cite{chipman1998bayesian, chipman2010bart, rovckova2019theory}, whereas for the random-design model, we consider two settings (regular grid and continuum) and apply different priors.  
In particular,  for the random-design \lj{models} we introduce a novel concept of isomorphic tree partitions which is crucial for the verification of the local entropy condition. Additionally, for the continuum setting of the random-design models, we introduce asymptotic $k$-$d$ tree-structured functions which \lj{can be used to approximate}  the true H\"{o}lder continuous function  with a required rate.
Our results also offer a framework for achieving optimal concentration rates with priors for the Poisson intensity supported on $(0,\infty)$ even when the true Poisson intensity $\lambda_0$ varies with $n$. 

\medskip

The rest of the paper is organized as follows. In Section \ref{Sec_BCART}, we introduce the Poisson BCART models, \lp{the mathematical formulation of the questions to be solved} and some notation that will be used throughout the paper. 
Section \ref{Sec_FD} and Section \ref{Sec_RD} focus on the fixed-design models and random-design models, respectively. Some further results and proofs are \lj{presented} in Section \ref{Sec_Pro_FD} for the fixed-design models and in Section \ref{Sec_Pro_RD} for the random-design models.
A general theory on posterior concentration and some technical proofs are given in the appendix.



\section{Poisson BCART models} \label{Sec_BCART}

  Consider a data set   $(\vk{X}, \vk{v}, \vk{N})=\big\{(\vk{x}_i,v_i, N_i)\big\}_{i=1}^n$ with $n$ observations. For the $i$-th observation, $\vk{x}_i=(x_{i1}, x_{i2},\ldots,x_{ip})$ is a vector of $p$ explanatory variables (or covariates) sampled from the space $\mathcal{X}=[0,1]^p$, $N_{i}$ is the count of events occurred during  exposure time $v_{i}\in(0,1]$. This type of count data is common in \lp{certain} applications, e.g.,  \cite{murray2021log, zhang2024bayesian, hashorva2026poisson}. 
 In a Poisson model, we assume 
\begin{equation} \label{eq:Poi}
    N_i \mid (\vk{x}_i,v_i) \ \stackrel{\text { }}{\sim} 
  \ \operatorname{Poi}\left(\lambda_0(\vk{x}_i) v_{i}\right)
\end{equation}
for the $i$-th observation, where the true Poisson \lj{intensity} function $\lambda_0: \mathcal X \rightarrow \R_+$ is unknown. A binary regression tree (also called CART) can be used to approximate $\lambda_0$ via a tree-structured function $\lambda$ of the form 
\BQN\label{lambda-b}
\lambda(\lj{\vk{x}})=\sum_{t=1}^b\lambda_t I_{(\vk{x}\in \mathcal{A}_t)},
\EQN
 where $\mathcal T=\{\mathcal{A}_t\}_{t=1}^b$ is a \xf{tree-induced} rectangular partition of $\mathcal{X}$, with the number of cells denoted by $b$, and $\vk \lambda=(\lambda_1,\lambda_2, \ldots, \lambda_b)$ is a vector of positive values. 
 In the following, a \lj{tree} partition $\mathcal T=\{\mathcal{A}_t\}_{t=1}^b$ is considered to include information of the tree topology and the splitting rules associated with each internal node.

Essentially, for the $i$-th observation with exposure $v_i$ and $\vk{x}_i\in 
\mathcal{A}_t$ for some $t$ ($t=1,2,\ldots, b$), we   specify the probability mass distribution for $N_i$ as
\begin{equation*}
p_{\lambda_t v_i}(m)= 
\frac{e^{-\lambda_t v_{i}} {(\lambda_t v_{i})}^{m}}{m !}, \ \ m=0,1,2,\ldots.
\end{equation*}
 It is commonly assumed that response variables $\{N_i\}_{i=1}^n$ within a terminal node are independent, and they are also independent across terminal nodes.

 Since a Poisson CART has two main components: a tree partition $\mathcal T$  and a parameter vector $\vk \lambda$,  a Bayesian analysis of the problem is conducted by specifying a prior distribution $\Pi(\vk{\lambda}, \mathcal{T})$,  and inference about $\vk{\lambda}$ and $\mathcal{T}$ will be based on the joint posterior $\Pi(\vk{\lambda}, \mathcal{T}| \vk{X},\vk{v}, \vk{N})$ using a suitable MCMC algorithm, see \cite{zhang2024bayesian, murray2021log}.   Since $\vk{\lambda}$ indexes the parametric model whose dimension depends on the number of terminal nodes of the tree, it is usually convenient to 
apply the relationship
\begin{equation}\label{eq:tree-Pi}
\Pi(\vk{\lambda}, \mathcal{T})=\Pi(\vk{\lambda}\mid\mathcal{T}) \Pi(\mathcal{T})
\end{equation}
and specify the tree prior distribution $\Pi(\mathcal{T})$ and the terminal node parameter prior distribution $\Pi(\vk{\lambda}\mid\mathcal{T})$, respectively.

Denote $\mathcal F$ to be a family of tree-structured functions   
\BQN\label{eq:FK}
\mathcal F=\LT\{\lambda:  \text{ of the form } \eqref{lambda-b} \text{ with some tree partition } \mathcal T \text{ and  parameter vector } \vk{\lambda}\RT\}.
\EQN

In this paper, we consider different constructions of $\mathcal F$ and corresponding prior distribution $\Pi(\vk{\lambda}, \mathcal T)$ on $\mathcal F$. 
Assume the true function $\lambda_0$ belongs to the space of uniformly $\lp{\alpha}$-H\"{o}lder continuous functions with 
 some $\lp{\alpha}\in (0,1]$, i.e.,
\BQN \label{eq:Hpa}
\mathcal H_{p}^\lp{\alpha} =\LT\{ f:  \mathcal X \mapsto \R_+; \ \norm{f}_{\mathcal H^\lp{\alpha}_p}:=\sup_{\vk x \neq \vk y\in  \mathcal X}\frac{\abs{f(\vk x)-f(\vk y)}}{\norm{\vk x-\vk y}_2^\lp{\alpha}}<\IF \RT\},
\EQN
with $\norm{\cdot}_2$ denoting the standard Euclidean norm.
We show that under suitable prior specification, the posterior  puts most of its probability mass around a small neighborhood of $\lambda_0$, and as the sample size increases the diameter of this neighborhood will go to zero at a fast pace. More precisely,  
for some $\vn_n\to 0$ satisfying $n \vn_n\to \IF$, we prove that, for any large enough $M>0$,
\BQNY
\Pi(\lambda\in \mathcal F: d_n(\lambda,\lambda_0)>M \vn_n | \vk{X}, \vk{v},\vk{N}) \to 0 \   \ \ \  
\EQNY
in  probability, as $n\to\IF$,  where $d_n(\cdot,\cdot)$ is a semimetric on $\mathcal F$.
  We follow the approach developed by Ghosal and \lj{van der} Vaart \cite{ghosal2007convergence} (see also the monograph \cite{ghosal2017fundamentals}) to prove the posterior concentration. A commonly used choice of semimetric $d_n(\cdot,\cdot)$ is the Hellinger distance, with which a desirable test function is available (see Lemma 2 in \cite{ghosal2007convergence}). However, there are some difficulties in proving the local entropy condition (3.2) in \cite{ghosal2007convergence}, by finding uniform upper and lower bounds of the required  form in Euclidean space unless some boundedness conditions for the prior are imposed. Instead, we shall use the empirical (i.e., covariate\xf{-} and exposure-dependent) $L_1$-distance, namely, for any two functions $\lambda_1(\vk x)$ and $\lambda_2(\vk x)$, $\vk x\in \mathcal X,$ 
$$
d_n(\lambda_1,\lambda_2)= \norm{\lambda_1-\lambda_2}_{1,n}:=\frac{1}{n}\sum_{i=1}^n v_i \abs{\lambda_1(\vk x_i)-\lambda_2(\vk x_i)}.
$$

We close this section by introducing some notation. 
We denote $\lesssim$, $\gtrsim$  and $\asymp$ to be, respectively, inequalities and equality up to a constant. The notation $P f$ will abbreviate $\int f dP$. Let 
$K(p_1,p_2)=\int p_1\log(p_1/p_2) d\nu$ stand for the 
Kullback-Leibler divergence between two nonnegative densities $p_1$ and $p_2$ relative to a $\sigma$-finite measure $\nu$. For discrete distributions, the measure $\nu$ is of discrete type, and thus the integral should be understood as a summation. We define additional discrepancy measures $V_k(p_1, p_2) =\int p_1\abs{\log(p_1/p_2)}^k d\nu$, and $V_{k,0}(p_1, p_2) =\int p_1\abs{\log(p_1/p_2) - K(p_1,p_2)}^k d\nu$ for $k>1$. 
Furthermore, we denote $\NN(\vn, B,d)$ to be the minimal number of $d$-balls of radius $\vn$ needed to cover a set $B$. For any $x\in \R$, we denote $\lfloor x \rfloor$ and $\lceil x\rceil$ to be the floor and ceiling functions of $x$. 
Moreover, for any function $\lambda(\vk x), \vk x\in \mathcal X$, denote the supremum norm as  $\norm{\lambda}_{\IF}=\sup_{\vk x\in \mathcal{X}} \abs{\lambda(\vk x)}.$  For any vector $\vk \lambda=(\lambda_1,\ldots,\lambda_K)\in \R^K$,  denote the $L_1$-norm as $\norm{\vk\lambda }_{1}=\sum_{1\le k\le K} \abs{\lambda_k}$ and the maximum norm as $\norm{\vk\lambda}_{\IF}=\max_{1\le k\le K} \abs{\lambda_k}$. We denote the $j$-th projection mapping of $E\in\R^p$ by $[E]_j=\{x_j: \vk x\in E\}$ and the length of an interval $I\subset\R$ by $\mathrm{len}(I)$.





\section{Fixed-design models} \label{Sec_FD}
We deal with the classical case where $(\vk X, \vk v)$ are treated as deterministic and Poisson assumption \eqref{eq:Poi} holds. We denote $P_{\lambda}^{(n)}$ to be the $n$-fold product measure of the $n$ independent observations under Poisson distribution with intensity function $\lambda$, i.e., $P_{\lambda}^{(n)} = \prod_{i=1}^n P_{\lambda(\vk x_i)v_i}$, where $P_{\lambda(\vk x_i)v_i}$ is the distribution with density $p_{\lambda(\vk x_i)v_i}$ relative to the counting measure. The corresponding expectation with respect to $P_{\lambda}^{(n)}$ is denoted by $E_{\lambda}^{(n)}$.  For notational simplicity,  the exposure $v_i$ and $ \vk{x}_{i}$ may be compressed if they are treated as deterministic. 

We introduce a family of tree-structured approximation functions $\mathcal F$ for the fixed-design model. Following the classical implementation of the \lj{BCART} model in \cite{chipman1998bayesian, chipman2010bart} and theoretical investigation under the fixed-design model in \cite{rovckova2019theory, rovckova2020posterior, linero2018bayesian}, we consider observed covariate values as potential splitting values in the recursive tree partitioning. 

\begin{definition}[Valid tree partition]\label{Def:valid}
   Given a covariate dateset $ \vk X=\{\vk x_i\}_{i=1}^n$, we denote by ${\mathcal T}=\{\mathcal{A}_t\}_{t=1}^K$ a tree partition of $\mathcal X$ generated  by using observed covariate values of $ \vk X$ as potential splitting values.  We say that $\mathcal{T}$ is $C$-valid if 
\BQNY
\abs{\mathcal{A}_t}:= \sum_{i=1}^n I_{(\vk x_i \in \mathcal{A}_t)}\ge C  \ \ \ \text{for all\ } \ t=1,\ldots, K.
\EQNY
 This means that each  rectangular cell $\mathcal{A}_t$ includes at least $C$  observations from $\vk X$.
\end{definition}

The constraint on the minimum number of observations is to make the local estimation meaningful and is usually implemented in practice; see \cite{chipman1998bayesian, chipman2010bart}. It is also crucial for theoretical studies, see \cite{rovckova2020posterior} and the inequality \eqref{eq:lamlam} below. Without loss of generality, we assume $C=1$ throughout this paper and write {\it valid tree partition} to mean that a tree \lp{partition} is 1-valid.

The family of tree-structured functions $\mathcal F$ considered here is defined as in \eqref{eq:FK} \lj{only} using  valid tree partitions. 
\COM{ 
For any fixed $K$, we denote $\mathcal V_K$ as a family of  valid tree partitions of $\mathcal X$ with $K$ terminal nodes, obtained by splitting $K-1$ times at observed values in $\mathcal X$. Further, define
\BQN\label{eq:FK2}
\mathcal F(\mathcal V_K)=\LT\{\lambda: \lambda(\vk x) =\sum_{t=1}^K\lambda_t I_{(\vk{x}\in \mathcal{A}_t)}, \vk \lambda =(\lambda_1, \ldots,\lambda_K)\in \R_+^K,  \{ \mathcal{A}_t\}_{t=1}^K\in \mathcal V_K\RT\} 
\EQN and 
\BQN\label{eq:F-set}
\mathcal F= \cup_{K=1}^\IF \mathcal F(\mathcal V_K).
\EQN
}
Now, we introduce a prior distribution $\Pi_n(\vk{\lambda}, \mathcal T)$ on $\mathcal F$ which is data-dependent (meaning that the prior distribution depends on the deterministic covariate  \lj{dataset} $\vk X$). Due to the relationship \eqref{eq:tree-Pi}, we assume a data-dependent tree prior $\Pi_n(\mathcal T)$ and a data-free prior $\Pi(\vk{\lambda} |\mathcal T)$ for $\vk \lambda$ given $ \mathcal T$. We follow the data-dependent tree prior introduced in \cite{chipman1998bayesian} with a modification suggested by \cite{rovckova2019theory}. 
\begin{assump}[$\vk X$-tree prior] \label{Ass:prior1}
A tree is generated through a branching process:
\begin{itemize}
\item[1.] Start with a single root node (with a depth $d=0$) encompassing the entire \lp{space $\mathcal X$.} 
\item[2.] For each terminal node, say $b$, it is split with probability
\BQN\label{eq:pk1}
p_{split}(b) =  a \gamma^{d(b)}I_{(\text{there exists a valid splitting rule at node } b)},\ \ \ 
\EQN
where $0<\gamma<1/2, \ 0<a<\log 2/4$ and $d(b)$ is the depth of the node $b$ in the tree (where the depth of a node means the number of  ancestor nodes of that node).  
Valid splitting rules are described below. 
\item[3.] A valid splitting rule for a node, say $b$, is generated as follows:  we  sample a valid splitting rule of the form $(x_{j_b}\le C_b)$, where $j_b$ is uniformly  sampled from available directions $\{1,2\ldots, p\}$ and $C_b$ is uniformly sampled from available distinct data values $\{x_{1j_b}, x_{2j_b}, \ldots, x_{nj_b}\}$. For a splitting rule to be valid, it is required that the rule associates at least one data observation to each of  its child nodes. 
\end{itemize}


\end{assump}

Next, for a given valid tree partition $\mathcal T$ we assume a flexible terminal node parameter prior on $\vk \lambda$. 
 
\begin{assump}[Terminal node parameter prior] \label{Ass:prior2}
  We assume, for a valid tree partition $\mathcal T$ with $K$ terminal nodes, the following independent prior
$$
\Pi(\vk \lambda |\mathcal T) = \prod_{t=1}^K \pi(\lambda_t),
$$
where $\pi(\lambda)$ is a probability density function supported on $(0,\infty)$.

\end{assump}

\COM{ 
\begin{remark}
We further assume a gamma prior for all $\lambda_{t}$ with hyper-parameters $\alpha, \beta>0$, that is, for $t=1,\ldots, K,$
\begin{equation}\label{eq:p_lambda}
\pi\left(\lambda_{t}\right)=\frac{\beta^{\alpha} {\lambda_{t}}^{\alpha-1} e^{-\beta \lambda_{t}}}{\Gamma(\alpha)},\ \ \lambda_t>0,
\end{equation}
with $\Gamma(\cdot)$ denoting the gamma function. 
    Note that the proof does not depend on the specific distribution chosen here, e.g., generalized inverse gamma function. 
\end{remark}
}

One of the prerequisites for optimal posterior concentration is optimal prior concentration which ensures that there is enough prior support around the truth (see the proof of condition C3 in Theorem \ref{Thm:2} below). This can be achieved by \lj{building up an approximating  $k$-$d$ tree partition} and showing that it has enough prior mass; see \cite{rovckova2020posterior, rovckova2019theory, jeong2023art}. To this end, we first recall the definition of a $k$-$d$ tree partition constructed from the covariate dataset $ \vk X$, followed by  a concept of regularity of the dataset  as in \cite{jeong2023art}.

\begin{definition}[$k$-$d$ tree partition] A $k$-$d$ tree partition with $K=2^{sp}$ terminal nodes is generated by cycling $s$ times over coordinate directions $\{1,\ldots, p\}$, $s\in\N$. At each tree depth, all nodes are split along the same coordinate direction at a median of the point set along that direction. Each split thus roughly halves the number of points inside the cell. 
    
\end{definition}

By the definition above, we see that in order for the dataset \lp{$\vk X$ to generate a valid $k$-$d$ tree partition}, the number of covariates $p$ should be relatively small compared to the number of observations $n,$ and thus we assume,
\BQN\label{eq:pn}
p\lesssim \log n.
\EQN 
In order to deal with the case where the true function $\lambda_0$ can potentially \lj{vary} with $n$, we introduce a notation $\kan$ which comes from a test result derived in Lemma \ref{Lem:test1} \lj{below}. That is, 
  \BQN\label{eq:kappan}
  \kan:= \frac{1}{32}\min\left(\frac{1}{20}, \frac{1}{16\delta_1}\right), 
  \EQN
  where $\delta_1:=\norm{\lambda_0}_\infty$. 
  We aim to prove posterior concentration results with a rate 
\BQN \label{eq:vnn}
\vn_n=n^{-\lp{\alpha}/(2\lp{\alpha}+p)} (\log n)^{1/2},
\EQN 
a classical near-minimax rate when approximating a single $\alpha$-H\"older continuous true function with $\alpha\in(0,1]$ in Gaussian models; see, e.g., \cite{rovckova2020posterior, rovckova2019theory}. We refer to Remarks \ref{Rem:M1}(b) below for further discussions on the posterior concentration rate.
\begin{definition}[Regular design]\label{Def:RegD}
     Given a covariate dataset $ \vk X$. Denote \lp{the corresponding $k$-$d$ tree partition by} $\widehat {\mathcal T}=\{\widehat \Omega_k\}_{k=1}^{\widehat K}$, \lj{with} $\whK=2^{s p}$ terminal nodes, $s\in \mathbb N$.  We say that $ \vk X$ is $U$-regular, for some $U>0,$ if
\BQN \label{eq:OmegaU}
\max_{1\le k\le \whK,\ 1\le j\le p} \mathrm{len}([\widehat \Omega_k]_j) \le U 2^{-s}
\EQN 
holds for any valid $k$-$d$ tree partition $\whT$ 
such that $\whK \asymp \kan n \vn_n^2/\log n$. 
 
\end{definition}


\begin{remarks}
a). The intuition for the  data regularity  is that the data must be sufficiently evenly distributed alongside each direction. 
Here, we follow the regularity definition as in \cite{jeong2023art} other than \cite{rovckova2020posterior}, since the former looks more explicit and thus easier to verify in practice.

b).  As discussed in \cite{jeong2023art}, the condition that \eqref{eq:OmegaU} holds for $s$ such that $\whK \asymp \kan n \vn_n^2/\log n$ implies that it holds for all $s$ such that $\whK \lesssim \kan n \vn_n^2/\log n$ . 

\end{remarks}

\lp{Before presenting the posterior concentration result for the fixed-design models, we collect some technical assumptions which will also apply to   the random-design models  discussed in Section \ref{Sec_RD} below. }

\begin{assump} [Technical assumptions] \label{Ass:Tech} Let $\lambda_0: \mathcal X \mapsto \R_+$ be a function in $\mathcal H_p^\lp{\alpha}$ defined in \eqref{eq:Hpa}. Define
$0<\delta_0:=\inf _{\vk x\in\mathcal X} \lambda_0(\vk x)\le \norm{\lambda_0}_{\infty}=\delta_1<\IF$, and  $v_0:=\min_{i=1}^n v_i\in(0,1]$. 
     With  $\kan$ and $\vn_n$ given in \eqref{eq:kappan} and \eqref{eq:vnn}, we assume there exist some $\alpha_0\in(0,2\alpha/(2\alpha+p))$ and $\alpha_1\in(0,p/(2\alpha+p))$ such that
\BQN
&& \delta_1 \lesssim n^{\alpha_1},\   \delta_0\gtrsim n^{-\alpha_0}, \
-\log v_0\lesssim \log n, \label{eq:Ass1}\\
&& \inf_{3\delta_0/4\le x \le 5\delta_1/4} \log \pi(x) \gtrsim -\log n,\label{eq:Ass2}\\
&&\delta_{0}^{-1} \kan^{-1-2\lp{\alpha}/p}\norm{\lambda_0}_{\mathcal H_p^\lp{\alpha}}^2  p^{\lp{\alpha}} =o\LT(  \log n  \RT).\label{eq:Ass3}
\EQN
\end{assump}
\COM{\xp{Adding remarks on the assumption \eqref{eq:Ass1}: I suggest use the following two conditions in replace of the first three of  \eqref{eq:Ass1}.
$$(i)\ \delta_1 \lesssim n^{\alpha_1}\ \textrm{for some}\ \alpha_1\in(0,p/(2\alpha+p));\qquad\qquad (ii)\ \delta_0\ge 4\kan \vn_n^2.$$
Condition (i) results from the verification of C4, wherein needs 
$$\frac{\kan n \vn_n^2}{\log n}\gtrsim n^{c}\ \textrm{for some}\ c\in(0,p/(2\alpha+p)).$$
It is equivalent to $\kan \gtrsim n^{c-p/(2\alpha+p)}$, which by a simple calculation is equivalent to (i) with $\alpha_1=p/(2\alpha+p)-c$.\\
Furthermore, conditions (i) and (ii) imply the third inequality in \eqref{eq:Ass1},
$$\log(\delta_0\kan\vn_n^2)\ge 2\log(\kan\vn_n^2)\gtrsim-\log n.$$
Since condition (i) on $\delta_1$ is a power function of $n$, to keep the symmetry, will we use a sufficient condition instead of (ii), e.g., $\delta_0\gtrsim n^{-\alpha_0}$ for some $\alpha_0\in(0,2\alpha/(2\alpha+p))$.
}}

\BT \label{Thm:2}

Denote by $\mathcal F$ the set of all valid tree-structured functions, equipped with  tree prior  $\Pi_n(\cdot, \cdot)$ described in Assumptions \ref{Ass:prior1} and \ref{Ass:prior2}. Assume the covariate dataset $\vk X$ is $U$-regular as defined in Definition \ref{Def:RegD}, with some $U>0.$ 
Under the technical assumptions in Assumption \ref{Ass:Tech}
we have, for any sufficiently large $M>0$,
\BQNY
\Pi_n\LT(\lambda\in\mathcal F:  \norm{\lambda-\lambda_0}_{1,n}\ge M \vn_n | \vk N \RT)\to 0
\EQNY
in $P_{\lambda_0}^{(n)}$-probability, as  $n\to \IF$.
\ET
\COM{ 
\xf{Some comments about the Theorem \ref{Thm:2}.}

\xf{{\bf Comment 1 on the assumptions \eqref{eq:Ass1} and \eqref{eq:Ass3} :} Since \eqref{eq:Ass3} is given to meet $a_n\lesssim\kappa_nn\vp_n^2/\log n$, but is conditioned on that $\delta_1\to\infty$. Maybe we could write the native form like
\BQN\label{Assu:main}
\frac{\norm{\lambda_0}^2_{\mathcal H_p^\lp{\alpha}}  p^{\lp{\alpha}}}{\delta_0\kappa_n^{1+2\lp{\alpha}/p}} =o(\log n).
\EQN
If we assume $\norm{\lambda_0}^2_{\mathcal H_p^\lp{\alpha}}  p^{\lp{\alpha}}$ is bounded away from $0$, then we have the following conclusions:
\begin{enumerate}
    \item[i)] \eqref{Assu:main} implies $1/\log n=o(\delta_0)$, i.e., $\delta_0$ should not be too small. Then, the requirement $\delta_0\ge 4\kappa_n\vp_n^2$ given to meet \eqref{eq:lam-lam0} is naturally satisfied. Meanwhile, the second assumption in \eqref{eq:Ass1} is also fulfilled. By the way, where is it used?
    \item[ii)] \eqref{Assu:main} implies $\kappa_n\log n\to\IF$ (need $\delta_0$ should not be too big), which induces the first assumption in \eqref{eq:Ass1}. 
    \item[iii)] The third assumption in \eqref{eq:Ass1} is fulfilled by i) and that $\delta_1\le \delta_0+\norm{\lambda_0}_{\mathcal H_p^\lp{\alpha}}  p^{\lp{\alpha}/2}$.
\end{enumerate}
\eqref{Assu:main} is a sufficient condition. In fact, we only need
$$\frac{4^{1+\lp{\alpha}}\norm{\lambda_0}^2_{\mathcal H_p^\lp{\alpha}} U^{2\lp{\alpha}}p^{\lp{\alpha}}}{\delta_0\kappa_n^{1+2\lp{\alpha}/p}\log n}<1.$$
}
\xf{{\bf Comment 2 about $v_0$ given in the right hand side of \eqref{eq:C2vn}:} We can drop $v_0$ without changing the proof. Since
$$ K(p_{v\lambda_1},p_{v\lambda_2})=v\lambda_1h(\lambda_2/\lambda_1)\quad \textit{and}\quad V_{2,0}(p_{v\lambda_1},p_{v\lambda_2})=v\lambda_1\log^2(\lambda_1/\lambda_2).$$
}
\xf{{\bf Comment 3 on the assumption \eqref{eq:Ass2}:} The interval $[\delta_0/2,3\delta_1/2]$ comes from estimation of $(\delta_0v_0\kappa_n)^{1/2}\vp_n$. In fact, by \eqref{eq:lam-lam0}, we have
$$(\delta_0v_0\kappa_n)^{1/2}\vp_n=2^{-1}\delta_0 v_0^{1/2}(\delta_0^{-1}\kappa_n)^{1/2}\vp_n\le \delta_0/4.$$
}
} 
\begin{remarks}\label{Rem:M1}
a). The sufficient conditions in \eqref{eq:Ass1}-\eqref{eq:Ass3} are flexible enough to include several possible combinations \lj{of} $\delta_0^{-1}, \delta_1, \norm{\lambda_0}_{\mathcal H_p^\lp{\alpha}}$ tending to infinity with some \lj{power} of $\log n$ (a common assumption in the literature,  e.g., \cite{rovckova2020posterior, jeong2023art}) and $\pi(x)$ being a generalized inverse gamma function. In particular, if the true function $\lambda_0$, \lj{$v_0$} and $p$ are all assumed to be constant (independent of $n$), conditions \eqref{eq:Ass1}-\eqref{eq:Ass3} are obviously satisfied. 

b). It is worth noting that the convergence rate $\vn_n$ given in \eqref{eq:vnn} is not unique for a concentration result \lj{as} in Theorem \ref{Thm:2}. Actually, following the same proof one can show that the power of $\log n$ can be made more flexible, i.e., $\vn_n'=n^{-\lp{\alpha}/(2\lp{\alpha}+p)} (\log n)^{\beta}$ with some $\beta\ge \lp{\alpha}/(p+2\lp{\alpha})$, where the critical value $\lp{\alpha}/(p+2\lp{\alpha})$ is assumed to ensure \eqref{eq:ann} 
holds for at least  constant true function $\lambda_0$ and $p$. It is clear that conditions \eqref{eq:Ass1} and \eqref{eq:Ass3} will be more relaxed with a slower rate $\vn_n$ (\lj{i.e.,} with larger $\beta$).

c). It can be seen from the proof of Theorem \ref{Thm:2} that \eqref{eq:Ass3} is given to satisfy some inequality $\whK\lesssim\kappa_nn\vp_n^2/\log n$, which also implies the inequality in \eqref{eq:pn}. Thus, \eqref{eq:pn} \lp{will be an implicit} assumption throughout the paper.
\end{remarks}

\COM{ 
\lp{If $\delta_0, \delta_1$ and $p$ are assumed to be constant independent of $n$, then the conditions of the above result including \eqref{eq:C1} will be  more specific. The theorem is as follows.}

\BT \label{Thm:3}
Let $\lambda_0: \mathcal X \mapsto \R_+$ be a function in $\mathcal H_p^\lp{\alpha}$, satisfying $0<\delta_0=\inf _{\vk x\in\mathcal X} \lambda_0(\vk x)\le \sup_{\vk x\in\mathcal X} \lambda_0(\vk x)=\delta_1<\IF$. 
Denote by $\mathcal F$ the set of all tree type functions with a valid partition, equipped with CMG-like tree prior  \eqref{eq:pk2} and any prior density $\pi(\lambda)$. Assume the dataset $\{\vk x_i\}_{i=1}^n$ is $U$-regular, with some $U>0,$ and $0<v_0\le\min_{i=1}^n v_i\le 1$ for all $n$.
 Assume (does it make sense now to just assume $\lambda_0$ does not depend on $n$?)
\BQN\label{eq:C2}
\norm{\lambda_0}_{\mathcal H_p^\lp{\alpha}} \lesssim  \sqrt{\log n}.
\EQN

Then, with $\vn_n=n^{-\lp{\alpha}/(2\lp{\alpha}+p)} (\log n)^{1/2}$, we have
\BQNY
\Pi\LT(\lambda\in\mathcal F: \norm{\lambda-\lambda_0}_{1,n}\ge M \vn_n | \vk N \RT)\to 0
\EQNY
in $\pp_{\lambda_0}^{(n)}$-probability as  $n\to \IF$, for any sufficiently large $M>0.$
\ET
}

Next, we present a result for the posterior tail probability of the number of terminal nodes of the approximating tree. The result shows that the posterior does not overshoot the oracle $n^{p/(2\lp{\alpha}+p)}$ too much, which is consistent with the classical Gaussian case, see e.g., \cite{rovckova2020posterior, rovckova2019theory}.
\BT [Poisson BCART does not overfit] \label{Thm:OF} 
 Let $K$ be the number of terminal nodes of the generated tree from the prior Assumption \ref{Ass:prior1}. Under the assumptions of Theorem \ref{Thm:2},
 we have, 
for  some large $C_0>0$,
$$
\Pi_n(K>C_0 n^{p/(2\lp{\alpha}+p)} | \vk N ) 
 \to 0 
$$ in $P_{\lambda_0}^{(n)}$-probability, as  $n\to \IF$.

\ET

\section{Random-design models}\label{Sec_RD}

We assume the \lj{covariate and exposure} data $(\vk X,\vk v)$ are unknown and 
$\{(\vk x_i, v_i, N_i)\}_{i=1}^n$ are assumed to be independent and identically distributed (IID) random vectors. For any positive function $\lambda(\vk x),$ define $\pp_{\lambda}$ to be the generic distribution of 
$(\vk x_i, v_i, N_i)$ with density $q_\lambda$ relative to a $\sigma$-finite measure $\mu$, where $( \vk{x}_i,v_i)$ obeys a common distribution $G(\vk x, v)$ (which is independent of $\lambda$) and the conditional distribution of $N_i$ given $(\vk x_i, v_i)$ follows a Poisson distribution as before, see \eqref{eq:Poi}.
Due to the  assumption of IID, we see that  $\pp_{\lambda}^{(n)}=  \pp_{\lambda}^n$ is  the joint distribution of $\{(\vk x_i, v_i, N_i)\}_{i=1}^n.$  The corresponding expectation is denoted by $\EE^{(n)}_\lambda$.

In the random-design case, there are no deterministic data points that could be used to construct the valid trees and the corresponding tree-structured function space for $\lambda$ as before. We shall consider two alternative settings: the {\em regular grid} and the {\em continuum}.  In the  regular grid  setting, we use a regular grid as \lp{potential} splitting values when generating trees,  following an idea from \cite{jeong2023art}. In the continuum setting, we make use of the \lp{available} full range of values in any direction when generating trees.  

\subsection{Regular grid setting}  \label{Sec: RG}
Consider a regular grid 
$$
\mathcal{Z}=\{(i-1/2)/b_n^{1/p}, i=1,\ldots, b_n^{1/p}\}^p,
$$
where $b_n$ is the number of points in $\mathcal Z$ such that $b_n^{1/p}$ is an integer. In this subsection, we shall consider  {\em $\mathcal Z$-tree partition}  $\mathcal T= \{\mathcal A_t\}_{t=1}^b$ where every split occurs at one coordinate of some point in $\mathcal Z$. 

The \lp{function} space $\mathcal F$ considered here is defined as \lp{in \eqref{eq:FK} \lj{only} using $\mathcal Z$-tree partitions.}
We introduce a $\mathcal Z$-dependent prior distribution $\Pi_n(\vk{\lambda}, \mathcal T)$ on $\mathcal F$. Because of the relationship \eqref{eq:tree-Pi}, we assume the following tree prior $\Pi_n(\mathcal T)$ and the same data-free prior $\Pi(\vk{\lambda} |\mathcal T)$ as in Assumption \ref{Ass:prior2}. 
\begin{assump}[$\mathcal Z$-tree prior] \label{Ass:prior1-1}
A  tree  is generated through a branching process \lp{as in Assumption \ref{Ass:prior1} where in \eqref{eq:pk1} the valid splitting rule is replaced by a $\mathcal Z$-induced splitting rule, which is  of the form $(x_{j_b}\le C_b)$, where $j_b$ is uniformly  sampled from available directions $\{1,2\ldots, p\}$ and $C_b$ is uniformly sampled from available grid values $\{z_{1j_b}, z_{2j_b}, \ldots, z_{b_n^{1/p}j_b}\}$. }
\COM{
\begin{itemize}
\item[1.] Start with a single root node encompassing the entire grid  $\mathcal Z$. 
\item[2.] For each terminal node, say $b$, it is made an internal  node, with probability
\BQN\label{eq:pk1-1}
p_{split}(b) =  a \gamma^{d(b)}I_{\{\text{there exists a splitting rule at node } b\}},\ \ \ 
\EQN
where $0<\gamma<1/2, \ 0<a<\log 2/4$
, and is made a terminal node otherwise. Splitting rules are generated as follows. 
\item[3.] 
We  sample a  splitting rule of the form $(x_{j_b}\le C_b)$, where $j_b$ is uniformly  sampled from available directions $\{1,2\ldots, p\}$ and $C_b$ is uniformly sampled from available grid values $\{z_{1j_b}, z_{2j_b}, \ldots, z_{b_n^{1/p}j_b}\}$. 
\end{itemize}
} 

\end{assump}

It can be shown similarly to Lemma 1 of \cite{jeong2023art}  
 that the regular grid $\mathcal Z$ is 3-regular on $\mathcal{X}$ in the sense of Definition \ref{Def:RegD}, for any $b_n$ such that  
 \BQN\label{eq:bn1}
b_n^{1/p}\gtrsim \kan  n\vn_n^2/\log n, 
 \EQN
 which makes the grid  dense enough  to ensure the existence of an approximating $k$-$d$ tree  satisfying $\widehat{K}\asymp \kan  n\vn_n^2/\log n$ (which entails the assumption \eqref{eq:pn}).
However,  too large  values for $b_n$ may harm the concentration rate, as also indicated in Remark 6 in \cite{jeong2023art}, and thus we   assume the following upper bound 
 \BQN\label{eq:bn2}
p^{-1}\log(b_n)\lesssim \log n.
 \EQN
This will be crucial in bounding the prior probability of the $k$-$d$ tree \lj{partition} generated from $\mathcal Z$, see \eqref{eq:PIB} and subsequent  arguments.
 These two constraints on $b_n$ are crucial and are valid for, e.g., $b_n=n^{cp}$ with some $c>p/(2\lp{\alpha}+p).$

\BT \label{Thm:mainG}
Let  $\mathcal F$ \lp{be defined as in \eqref{eq:FK} using $\mathcal Z$-tree partitions, and the tree prior $\Pi_n(\cdot, \cdot)$ be given in Assumption \ref{Ass:prior1-1} and Assumption \ref{Ass:prior2}.}  Assume \eqref{eq:bn1}-\eqref{eq:bn2} hold. 
Under the technical assumptions in Assumption \ref{Ass:Tech}
we have, for any large $M>0,$
\BQNY
\Pi_n\LT(\lambda\in\mathcal F: \norm{\lambda-\lambda_0}_{1,n}\ge M \vn_n | (\vk X, \vk v, \vk N) \RT)\to 0
\EQNY
in $\pp_{\lambda_0}^{(n)}$-probability, as  $n\to \IF$. 
\ET
\COM{ 
Similar arguments as for Theorem \ref{Thm:OF} yield the following result.
\BT [Poisson BCART does not overfit] \label{Thm:OF2} 
 Let $K$ be the number of terminal nodes of the generated tree from the prior Assumption \ref{Ass:prior1-1}. Under the assumptions of Theorem \ref{Thm:mainG}, we have, 
with   some large $C_0>0$,
$$
\Pi_n(K>C_0 n^{p/(2\lp{\alpha}+p)} | (\vk X, \vk v, \vk N) ) 
 \to 0 
$$ in $P_{\lambda_0}^{(n)}$-probability, as  $n\to \IF$.

\ET
} 
\subsection{Continuum setting} \label{Sec:FR}
We consider the so-called flexible tree partitions (i.e., splits can occur everywhere in the domain $\mathcal X$, cf. \cite{jeong2023art}) which gives us a largest tree-structured function space $\mathcal F$ \lp{defined as in \eqref{eq:FK} using flexible tree partitions.}
Now, we introduce an $n$-independent prior distribution $\Pi(\vk{\lambda}, \mathcal T)$ on $\mathcal F$. 
We assume the following tree prior $\Pi(\mathcal T)$ and the same  prior $\Pi(\vk{\lambda} |\mathcal T)$ as in Assumption \ref{Ass:prior2}. 
\begin{assump}[Flexible tree prior] \label{Ass:prior1-2}
A  tree  is generated through a branching process \lp{as in Assumption \ref{Ass:prior1} where the splitting probability \eqref{eq:pk1} is replaced by
$p_{split}(b) =  a \gamma^{d(b)}$.  A splitting rule for a node, say $b$, is generated as follows: 
we  sample a  splitting rule of the form $(x_{j_b}\le C_b)$, where $j_b$ is uniformly  sampled from directions $\{1,2\ldots, p\}$ and $C_b$ is uniformly sampled from the available range $[r_{1j_b}, r_{2j_b}]$ in direction $j_b$.}
\COM{ 
A tree is generated through a branching process:
\begin{itemize}
\item[1.] Start with a single root node encompassing the entire space $\mathcal X$. 
\item[2.] For each terminal node, say $b$, it is made an internal  node, with probability
\BQN\label{eq:pk1-2}
p_{split}(b) =  a \gamma^{d(b)},\ \ \ 
\EQN
where $0<\gamma<1/2, \ 0<a<\log 2/4$
, and is made a terminal node otherwise. 
\item[3.] A splitting rule for a node, say $b$, is generated as follows: 
we  sample a  splitting rule of the form $(x_{j_b}\le C_b)$, where $j_b$ is uniformly  sampled from directions $\{1,2\ldots, p\}$ and $C_b$ is uniformly sampled from the available range $[r_{1j_b}, r_{2j_b}]$ in direction $j_b$. 
\end{itemize}
} 

\end{assump}

\BT \label{Thm:mainFR}
Let  $\mathcal F$ be defined as in \lp{\eqref{eq:FK} using \lp{flexible tree partitions}, and the tree prior $\Pi(\cdot, \cdot)$ be given} in Assumption \ref{Ass:prior1-2} and Assumption \ref{Ass:prior2}. 
Under the technical assumptions in Assumption \ref{Ass:Tech}
we have, for any large $M>0,$
\BQNY
\Pi\LT(\lambda\in\mathcal F: \norm{\lambda-\lambda_0}_{1,n}\ge M \vn_n | (\vk X, \vk v, \vk N) \RT)\to 0
\EQNY
in $\pp_{\lambda_0}^{(n)}$-probability, as  $n\to \IF$. 
\ET
Similar arguments as for Theorem \ref{Thm:OF} yield the following result for the random-design models \lj{under} either regular grid or continuum setting.
\BT [Poisson BCART does not overfit] \label{Thm:OF3} 
 Let $K$ be the number of terminal nodes of the generated tree from either prior Assumption \ref{Ass:prior1-1} or prior Assumption \ref{Ass:prior1-2}. Under corresponding notation and assumptions of Theorem \ref{Thm:mainG} or Theorem \ref{Thm:mainFR}, 
 we have, 
for  some large $C_0>0$,
$$
\Pi_n(K>C_0 n^{p/(2\lp{\alpha}+p)} | (\vk X, \vk v, \vk N) ) 
 \to 0 
$$ in $\pp_{\lambda_0}^{(n)}$-probability, as  $n\to \IF$.

\ET


\begin{remark}
It is worth remarking that the random empirical $L_1$-distance is used   in Theorem \ref{Thm:mainG} and Theorem \ref{Thm:mainFR}. It would be interesting to derive some results for  the average weighted $L_1(G)$-distance defined as  
$$
\norm{\lambda_1-\lambda_2}_{1,G}:=\int v \abs{\lambda_1(\vk x)-\lambda_2(\vk x)}dG(\vk x,v).
$$
Our conjecture is that under some stronger conditions, 
\BQNY
\Pi\LT(\lambda\in\mathcal F: \norm{\lambda-\lambda_0}_{1,G}\ge M \vn_n | (\vk N, \vk v, \vk X) \RT)\to 0
\EQNY
holds in $\pp_{\lambda_0}^{(n)}$-probability, as  $n\to \IF$. This is left as future work.

\end{remark}

\section{Further results and proofs for the fixed-design models} \label{Sec_Pro_FD}

\lp{The main results for the fixed-design model are established by verifying conditions C1-C4 in Theorem \ref{Thm:M}, following a standard approach commonly used in the posterior concentration literature. We begin by deriving several preliminary lemmas, which pave the way for a rigorous and detailed proof.}

Following some ideas from Lemma A.2 of \cite{giordano2026nonparametric}, we first prove the existence of a test function that could be used to satisfy the required conditions similar to  Eq. (2.2) in \cite{ghosal2007convergence}, see condition C1 in Theorem \ref{Thm:M}.

\BEL \label{Lem:test1} Consider 
$\lambda_0: \mathcal X \mapsto \R_+$, \lj{with $\delta_1=\norm{ \lambda_0}_\infty.$}
For any function $\lambda_1:  \mathcal X \mapsto \R_+$, 
there exists a test function $\phi_{\lambda_1}$ (as a function of $\vk N$) satisfying, for all $n\in \N$,
\BQNY
P_{\lambda_0}^{(n)} \phi_{\lambda_1} \le  e^{-C_{\lambda_0} n \norm{\lambda_1-\lambda_0}_{1,n}  \min\{1, \norm{\lambda_1-\lambda_0}_{1,n}\}}
\EQNY
and 
\BQNY
\sup_{\lambda: \norm{\lambda-\lambda_1}_{1,n}\le \frac{1}{4} \norm{\lambda_1-\lambda_0}_{1,n}} P_{\lambda}^{(n)} (1- \phi_{\lambda_1} ) \le   e^{-C_{\lambda_0} n \norm{\lambda_1-\lambda_0}_{1,n}  \min\{1, \norm{\lambda_1-\lambda_0}_{1,n}\}},
\EQNY
where $C_{\lambda_0}=\min(1/20, 1/(16\delta_1))/32$.
\EEL

{\bf Proof:} Define
$$
A=\{\vk{x}\in\mathcal X: \lambda_1(\vk{x})\ge \lambda_0(\vk{x})\},\ \ \ A^c=\{\vk{x}\in\mathcal X: \lambda_1(\vk{x})< \lambda_0(\vk{x})\}.
$$
Then, we have
\BQN\label{eq:lam10}
\norm{\lambda_1-\lambda_0}_{1,n} =\frac{1}{n} (\Lambda_1(A)-\Lambda_0(A)+ \Lambda_0(A^c)-\Lambda_1(A^c)),
\EQN
where, for any $D\subseteq \mathcal X$ and any $j=0,1,$ 
$
\Lambda_j(D)=\sum_{i: \vk{x}_i\in D}\lambda_j(\vk{x}_i) v_i.
$
The rest of the proof relies on some ideas from the proof of Lemma A.2 of \cite{giordano2026nonparametric}. We discuss two cases below, recalling the following two inequalities for a Poisson random variable $Y$ (see Eq. (A.3) of \cite{giordano2026nonparametric}),
\BQNY
\max\LT\{\pk{Y-\E{Y} \ge y}, \pk{Y-\E{Y} \le -y}\RT\}\le \exp\LT(-\frac{y^2}{2(y+\E{Y})}\RT), \ \ \ y>0.
\EQNY

\underline{Case 1: $\Lambda_1(A)-\Lambda_0(A)\ge \Lambda_0(A^c)-\Lambda_1(A^c)$.} In this case, we have, from \eqref{eq:lam10} that
\BQN\label{eq:Lam10A}
\Lambda_1(A)-\Lambda_0(A)\ge \frac{n}{2} \norm{\lambda_1-\lambda_0}_{1,n}.
\EQN
 We define 
\BQNY
\phi_{1,A}=I_{(\sum_{i: \vk{x}_i\in A} N_i -\Lambda_0(A) \ge \eta_n)}, \ \ \  \eta_n=\frac{n}{8} \norm{\lambda_1-\lambda_0}_{1,n}.
\EQNY
Since $\sum_{i: \vk x_i\in A} N_i $ is Poisson distributed with parameter $\Lambda_0(A)$ under probability measure $P_{\lambda_0}^{(n)}$, it follows  that 
\BQNY
P_{\lambda_0}^{(n)} \phi_{1, A} &=&P_{\lambda_0}^{(n)}\LT(\sum_{i: \vk{x}_i\in A} N_i -\Lambda_0(A) \ge \eta_n\RT)\\
&\le& \exp\LT(-\frac{\eta_n^2}{4\max\{\eta_n, \Lambda_0(A) \}}\RT).
\EQNY
Further, since $\Lambda_0(A)\le n \delta_1$, inserting the expression of $\eta_n$, we obtain
\BQNY
P_{\lambda_0}^{(n)} \phi_{1, A}  \le \exp\LT(-\frac{1}{32} n \norm{\lambda_1-\lambda_0}_{1,n} \min\LT\{1, \frac{\norm{\lambda_1-\lambda_0}_{1,n}}{8\delta_1} \RT\}\RT).
\EQNY
Next, for any $\lambda: \mathcal X \mapsto \R_+$ such that $\norm{\lambda-\lambda_1}_{1,n}\le \frac{1}{4} \norm{\lambda_1-\lambda_0}_{1,n}$, we have
\BQNY
P_{\lambda}^{(n)} (1-\phi_{1, A}) &=&P_{\lambda}^{(n)}\LT(\sum_{i: \vk{x}_i\in A} N_i -\Lambda_0(A) < \eta_n\RT)\\
&=& P_{\lambda}^{(n)}\LT(\sum_{i: \vk{x}_i\in A} N_i -\Lambda(A) < \eta_n-\Lambda(A)+\Lambda_1(A)+\Lambda_0(A)-\Lambda_1(A)\RT),
\EQNY where
$
\Lambda(A)=\sum_{i: \vk{x}_i\in A}\lambda(\vk{x}_i) v_i.
$
It follows from \eqref{eq:Lam10A} that
$$
\abs{\Lambda(A)-\Lambda_1(A) } \le n \norm{\lambda-\lambda_1}_{1,n}\le \frac{n}{4} \norm{\lambda_1-\lambda_0}_{1,n}\le \frac{1}{2}( \Lambda_1(A)-\Lambda_0(A)).
$$
This implies that
\BQNY
-\eta_n+(\Lambda(A)-\Lambda_1(A) )+(\Lambda_1(A)-\Lambda_0(A))\ge  \frac{1}{2}( \Lambda_1(A)-\Lambda_0(A))-\eta_n\ge \eta_n. 
\EQNY
Thus, similarly to the bound for $P_{\lambda_0}^{(n)} \phi_{1, A},$
\BQNY
P_{\lambda}^{(n)} (1-\phi_{1, A}) &\lp{\le}&P_{\lambda}^{(n)}\LT(\sum_{i: \vk{x}_i\in A} N_i -\Lambda(A) < -\eta_n\RT)\\
&\le& \exp\LT(-\frac{\eta_n^2}{4\max\{\eta_n, \Lambda(A) \}}\RT)\\
&\le& \exp\LT(-\frac{1}{32} n \norm{\lambda_1-\lambda_0}_{1,n} \min\LT\{1, \frac{n \norm{\lambda_1-\lambda_0}_{1,n}}{8\Lambda(A)} \RT\}\RT).
\EQNY
Further, we have
\BQNY
\Lambda(A)&=& n ||\lambda||_{1,n}\le n\LT(||\lambda_1-\lambda||_{1,n}+\norm{\lambda_1-\lambda_0}_{1,n}+||\lambda_0||_{1,n}\RT)\\
&\le& n (5/4 \norm{\lambda_1-\lambda_0}_{1,n} +\delta_1)\\
&\le& 2n\max\LT\{5/4 \norm{\lambda_1-\lambda_0}_{1,n},\delta_1\RT\}.
\EQNY
Therefore, for any $\lambda: \mathcal X \mapsto \R_+$ such that 
$\norm{\lambda-\lambda_1}_{1,n}\le  \frac{1}{4} \norm{\lambda_1-\lambda_0}_{1,n}, $
\BQNY
P_{\lambda}^{(n)} (1-\phi_{1, A}) \le \exp\LT(-\frac{1}{32} n \norm{\lambda_1-\lambda_0}_{1,n} \min\LT\{\frac{1}{20}, \frac{\norm{\lambda_1-\lambda_0}_{1,n}}{16\delta_1} \RT\}\RT).
\EQNY

\underline{Case 2: $\Lambda_1(A)-\Lambda_0(A)< \Lambda_0(A^c)-\Lambda_1(A^c)$.}
In this case, we have, from \eqref{eq:lam10} that
\BQNY 
\Lambda_0(A^c)-\Lambda_1(A^c)\ge \frac{n}{2} \norm{\lambda_1-\lambda_0}_{1,n}.
\EQNY
 We define 
\BQNY
\phi_{1,A^c}=I_{(\sum_{i: \vk{x}_i\in A^c} N_i -\Lambda_0(A^c) \le - \eta_n)}.
\EQNY
Arguing as above, we can show that
\BQNY
&&P_{\lambda_0}^{(n)} \phi_{1, A^c}  \le \exp\LT(-\frac{1}{32} n \norm{\lambda_1-\lambda_0}_{1,n} \min\LT\{1, \frac{\norm{\lambda_1-\lambda_0}_{1,n}}{8\delta_1} \RT\}\RT),\\
&& P_{\lambda}^{(n)} (1-\phi_{1, A^c}) \le \exp\LT(-\frac{1}{32} n \norm{\lambda_1-\lambda_0}_{1,n} \min\LT\{\frac{1}{20}, \frac{\norm{\lambda_1-\lambda_0}_{1,n}}{16\delta_1} \RT\}\RT).
\EQNY
The proof is then concluded, by setting
\BQNY
\phi_{\lambda_1}= \phi_{1, A}I_{(\Lambda_1(A)-\Lambda_0(A)\ge \Lambda_0(A^c)-\Lambda_1(A^c))} + \phi_{1, A^c} I_{(\Lambda_1(A)-\Lambda_0(A)< \Lambda_0(A^c)-\Lambda_1(A^c))},
\EQNY
and choosing $C_{\lambda_0}=\min(1/20, 1/(16\delta_1))/32.$
\QED

\COM{ 

\BEL  \label{Lem:test2}
Let $\mathcal G_n \subset \mathcal F$ be measurable sets satisfying 
$$
\log(\mathcal N (\vn_n/2, \mathcal G_n, \norm{\cdot}_{1,n} ))\le C_3 n \vn_n^2.
$$
With $C_0$ as in Lemma \eqref{Lem:test1}, we have  that there exists some $\phi_n$, such that
\BQNY
P_{\lambda_0}^{(n)} \phi_{n} \le 2 e^{-(C_0M^2-C_3) n  \vn_n^2}
\EQNY
and 
\BQNY
\sup_{\lambda\in \mathcal F_n: \norm{\lambda-\lambda_1}_{1,n}\ge M\vn_n}  P_{\lambda}^{(n)}(1- \phi_{n} ) \le 2 e^{-C_0 M^2 n \vn_n^2},
\EQNY
for any large enough $M$.
\EEL

{\bf Proof of Lemma \ref{Lem:test2}:}  The  proof follows similarly as in the proof of Lemma A.3 of \cite{giordano2026nonparametric}.
} 
The following lemma is useful for the verification of condition C2 in Theorem \ref{Thm:M}.
\BEL  \label{Lem:Ball}
Let $p_{\lambda_1}$ and $ p_{\lambda_2}$ be the probability mass function of two Poisson distributions, with parameters $\lambda_1$ and $\lambda_2$, respectively. If $\lambda_2/\lambda_1\in(1/2,3/2)$, then
$$K(p_{\lambda_1},p_{\lambda_2}) \le \frac{2}{\lambda_1}(\lambda_2-\lambda_1)^2, \  \ \
V_{2,0}(p_{\lambda_1},p_{\lambda_2})\le \frac{4}{\lambda_1}(\lambda_2-\lambda_1)^2. 
 $$

\EEL

{\bf Proof:}  It follows that
\BQNY
K(p_{\lambda_1}, p_{\lambda_2})& = &\sum_{k=0}^\IF \frac{\lambda_1^k}{k!} e^{-\lambda_1} \log\LT(\LT( \lambda_1 /\lambda_2 \RT)^k e^{\lambda_2-\lambda_1}\RT)   \\
&=& \lambda_1 \log\LT( \lambda_1/\lambda_2 \RT) +\lambda_2-\lambda_1\\
&=& \lambda_1 \LT(  \lambda_2/\lambda_1 -1-\log\LT( \lambda_2/\lambda_1 \RT)\RT)
\EQNY
and
\BQNY
V_2(p_{\lambda_1}, p_{\lambda_2})& = &\sum_{k=0}^\IF \frac{\lambda_1^k}{k!} e^{-\lambda_1} \LT(\log\LT(\LT( \lambda_1/\lambda_2 \RT)^k e^{\lambda_2-\lambda_1}\RT) \RT)^2  \nonumber \\
&=&
(\lambda_1+\lambda_1^2)\log^2(\lambda_1/\lambda_2)+2\lambda_1(\lambda_2-\lambda_1)\log(\lambda_1/\lambda_2)+(\lambda_2-\lambda_1)^2. \nonumber
\EQNY
Furthermore,
\BQNY
V_{2,0}(p_{\lambda_1},p_{\lambda_2})=V_{2}(p_{\lambda_1},p_{\lambda_2})-K^2(p_{\lambda_1},p_{\lambda_2})=\lambda_1 \log^2(\lambda_1/\lambda_2).
\EQNY
\COM{I suggest to use $V_{2,0}$ instead of $V_2$, since from above 
\BQNY V_2(p_{\lambda_1},p_{\lambda_2})&=&
(\lambda_1+\lambda_1^2)\log^2(\lambda_1/\lambda_2)+2\lambda_1(\lambda_2-\lambda_1)\log(\lambda_1/\lambda_2)+(\lambda_2-\lambda_1)^2 \\
&=&\lambda_1\log^2(\lambda_1/\lambda_2)+K^2(p_{\lambda_1},p_{\lambda_2}),
\EQNY
and thus 
$$V_{2,0}(p_{\lambda_1},p_{\lambda_2})=V_{2}(p_{\lambda_1},p_{\lambda_2})-K^2(p_{\lambda_1},p_{\lambda_2})=\lambda_1\log^2(\lambda_1/\lambda_2)\le \frac{\lambda_1}{\min{^2}\{\lambda_1,\lambda_2\}}(\lambda_1-\lambda_2)^2.$$
Moreover, by $\log x \le x-1,\ x>0$, we have
$$K(p_{\lambda_1}, p_{\lambda_2})\le \lambda_1(\lambda_1/\lambda_2-1)+\lambda_2-\lambda_1=\frac{1}{\lambda_2}(\lambda_1-\lambda_2)^2.$$
} 
Next, it is easy to check that 
$$h(u):=u-1-\log u \le 2(u-1)^2\ \text{and} \ \abs{\log u} \le 2|u-1|,\ \forall u\in(1/2,3/2).$$
Thus, it follows, with $\lambda_2/\lambda_1\in(1/2,3/2)$,  that 
$$K(p_{\lambda_1},p_{\lambda_2})=\lambda_1 h(\lambda_2/\lambda_1)\le 2(\lambda_2-\lambda_1)^2/\lambda_1, \ \ \ \  
V_{2,0}(p_{\lambda_1},p_{\lambda_2})\le 4(\lambda_2-\lambda_1)^2/\lambda_1.$$
The proof is complete.  \QED

We denote $\mathcal V_K$ to be a family of valid tree partitions of $\mathcal X$ with $K$ terminal nodes, see Definition \ref{Def:valid}. 
The following result is Lemma 3.1 in \cite{rovckova2020posterior} (with a misprint corrected), which gives an upper bound \lj{for} the number of  valid tree partitions for each given $K$, denoted by $\Delta(\mathcal V_K)$.
\BEL \label{lem:nTK}
For the set of valid tree partitions with $K-1$ splits, we have
\BQNY
\Delta(\mathcal V_K)\le
\frac{p^{K-1} n! (K-1)! }{(n-K+1)!}, \ \ \ \ K\ge 2.
\EQNY
\EEL
{\bf Proof:} The proof follows from the method of mathematical induction. Obviously, $\Delta(\mathcal V_1)=1$ and $\Delta(\mathcal V_2)\le np$. Further note that $\Delta(\mathcal V_K)\le \Delta(\mathcal V_{K-1}) (K-1)(n-(K-2)) p$ for any $K\ge 2,$ which follows from the fact that for each of the $\Delta(\mathcal V_{K-1}) $ tree partitions  there will be at most $(n-(K-2))$ next splits along one of the $p$ coordinates for any of the potential $K-1$  terminal nodes to be chosen. \QED

\COM{ 
We assume a prior distribution $\Pi(\cdot)$ on $\mathcal F$, through a prior  on the tree $\mathcal T$ (including the tree topology characterized by $K$ and partition $\{ \mathcal{A}_t\}_{t=1}^K$) and the prior on the hight parameter vector $\vk \lambda\in \R^K_+$. It is usually convenient to apply the relationship
\BQN\label{eq:tree-Pi}
\Pi(\vk \lambda, \mathcal T) = \Pi(\vk \lambda |\mathcal T)  \Pi(\mathcal T).
\EQN
For these priors, it seems hard  to derive useful bounds for the tail probability and the probability mass function of the number of terminal nodes.  Instead, as in  \cite{rovckova2019theory} we work under an alternative assumption for the probability of splitting a terminal node; see the lemma below for details. } 

As discussed in \cite{coram2006consistency} and \cite{rovckova2019theory}, the tail behavior  of the number of terminal nodes of the tree partition  \lj{is crucial for controlling overfitting and establishing the posterior concentration result}. The standard prior Assumption \ref{Ass:prior1} entails the following upper bound which has been proved to be sufficient.

\BEL Let $K$ be the number of terminal nodes of a valid tree partition generated 
under the tree  prior Assumption \ref{Ass:prior1}. 
Then
\begin{equation}\label{eq:p_K_upp}
\Pi_n(K>k )\le e^{-2a_0 (k-1)\log (2k-1)}, \ \  k=  2, 3, \ldots
 \end{equation}
holds for any positive $a_0$ such that $a_0<1/2-2a/\log 2.$

\EEL

{\bf  Proof}: 
First, note that the tail probability is upper bounded by the tail probability 
$\Pi(K>k)$, where $\Pi(\cdot)$ is a data-independent tree topology prior as described in steps 1-2 of Assumption \ref{Ass:prior1}  with \eqref{eq:pk1} replaced by $p_{split}(b) =  a \gamma^{d(b)}$. The rest of the proof 
follows from similar arguments as Lemma 5.1 in \cite{rovckova2019theory}. Denote $X$ to be the total number of nodes in a tree with $K$ terminal nodes. Clearly, $X=2K-1$. Using Lemma 5.1 in \cite{rovckova2019theory} (with a small correction), we have, for any $c>0,$
\BQN \label{eq:pXk}
\Pi(X>k) \le e^{-(k-1)c +(e^{2c}-1)\mu},
\EQN 
where $\mu=\sum_{i=1}^k p_i$, with $p_i$ being the splitting probability of node $i$ (nodes are ordered in a top-down left-to-right fashion, the root node is indexed 0). It is noted that, for $k\ge 2,$
\BQNY
\mu\le \sum_{d=1}^{\lfloor\log_2 k\rfloor+1} (a \gamma^d) 2^d \le a (\log_2 k +1)\le 2a \log_2 k.
\EQNY
\COM{If $a_0$ is chosen such that $a\le \frac{\log 2}{2}(\frac{1}{2}-a_0)$, then by choosing $c=\log k/2$ in \eqref{eq:pXk} we have
\BQNY
\Pi(X>k)\le e^{-(k-1)c +(e^{2c}-1)\mu} = e^{-\frac{1}{2}(k-1)\log k +(k-1)\mu}\le e^{-a_0 (k-1)\log k}.
\EQNY
}
Choosing $c=\log k/2$ in \eqref{eq:pXk}, we have
\BQNY
\Pi(X>k)\le e^{-\frac{1}{2}(k-1)\log k +2a(k-1)\log_2 k}\le e^{-a_0 (k-1)\log k}
\EQNY
holds for any $a_0\in(0,1/2-2a/\log 2)$. This implies
\BQNY
\Pi_n(K>k)\le \Pi(K>k)= \Pi(X>2k-1)\le e^{-2a_0 (k-1)\log (2k-1)}.
\EQNY The proof is complete. 
\QED

\COM{
{\bf Prior 2:} DMS paper suggests the following:
\begin{itemize}
\item[1.] Suppose the number of terminal nodes in a tree $b$ follows a trancated Poisson distribution with parameter $\beta$, i.e.,
\BQNY
p(b) = \frac{\beta^b}{(e^\beta-1) b!}, \ \ \ b=1,2,\cdots.
\EQNY

\item[2.] Given the number of leaves $b$, a tree is chosen uniformly at random from a set of all available valid trees with $b$ terminal nodes.
\item[3.] For each of the internal node, assign uniformly at random the splitting rule so that the resulting tree is valid (different from literature).

\end{itemize}
}



The following result gives an approximation error of the $k$-$d$ tree-structured function to  a H\"{o}lder continuous function, see similar results in Lemma 3.2 of \cite{rovckova2020posterior} and  Theorem 1 of \cite{jeong2023art}.

\BEL\label{Lem:RApp}
Assume $\lambda_0\in \mathcal H_p^\lp{\alpha}$ \lj{and  that} 
$\vk X$ is $U$-regular as defined in Definition \ref{Def:RegD}. For a valid $k$-$d$ tree  \lp{partition  $\whT=\{\widehat\Omega_t\}_{t=1}^{\whK}$,} 
we define a tree-structured   function as $$\lambda^{\widehat{\mathcal T}}_{0} (\vk x) = \sum_{t=1}^{\whK}  \lambda^{\widehat{\mathcal T}}_{0,t} I_{(\vk x\in \widehat\Omega_t)}, \ \ \  {\lambda}^{\widehat{\mathcal T}}_{0,t}= \frac{1}{|\widehat\Omega_t|}\sum_{\lp{i:}\vk x_i \in \widehat\Omega_t}\lambda_0(\vk x_i), \ t=1,\ldots, \whK=2^{sp},$$ 
\lj{with some $s\in\N$}. Then, we have
\BQNY
\norm{\lambda_0-\lambda^{\whT}_{0}}_{\IF}\le \norm{\lambda_0}_{\mathcal H_p^\lp{\alpha}} U^{\lp{\alpha}}p^{\lp{\alpha}/2}/ \whK^{\lp{\alpha}/p}.
\EQNY 
 
\EEL

{\bf Proof:} 
For any $\vk x \in \mathcal X$, there exists some $\widehat\Omega_t$ such that $\vk x\in \widehat\Omega_t$. \lp{It follows from the H\"older continuity and the $U$-regularity of $\vk X$ that} 
\BQNY
\abs{\lambda_0(\vk x)-\lambda^{\whT}_{0}(\vk x) } & \le&  \frac{1}{|\widehat\Omega_t|}\sum_{\lp{i:}\vk x_i \in \widehat\Omega_t} \abs{\lambda_0(\vk x)-\lambda_0(\vk x_i)}\\
& \le& \norm{\lambda_0}_{\mathcal H_p^\lp{\alpha}} \frac{1}{|\widehat\Omega_t|}\sum_{\lp{i:}\vk x_i \in \widehat\Omega_t} \abs{\abs{ \vk x-\vk x_i}}_2^{\lp{\alpha}}\\
&\le & \norm{\lambda_0}_{\mathcal H_p^\lp{\alpha}} (\sqrt{p} U 2^{-s}) ^\lp{\alpha}.
\EQNY
By the arbitrariness of $\vk x$ in the above, we conclude that the claim follows. \QED

The following lemma gives a lower bound for the prior probability of a valid $k$-$d$ tree \lj{partition} which is a crucial result for the verification of C3 in Theorem \ref{Thm:M}. 

\BEL \label{Lem:k-d-lower}
Consider the tree prior in Assumption \ref{Ass:prior1}. Let $\whT$ be a  valid $k$-$d$ tree \lp{partition}, satisfying 
$\whK \lesssim \xf{\kan}n \vn_n^2/\log n$. Then, 
\BQN\label{eq:PinT1}
-\log(\Pi_n(\whT)) \lesssim \kan n\vn_n^2.  
\EQN
\EEL

{\bf Proof:} The proof follows similarly as in Lemma 6.1 of \cite{rovckova2019theory}. 
Denote $\whK=2^{sp}$ for some integer $s>0.$
 It is noted that
\BQN\label{eq:Pin-T-0}
\Pi_n(\whT)\ge (1-a\gamma^{sp})^{\whK}\prod_{d=0}^{sp-1}(a \gamma^d)^{2^d} \LT(\frac{1}{pn}\RT)^{\whK -1}. 
\EQN
Since
\BQNY
\prod_{d=0}^{sp-1}(a \gamma^d)^{2^d} \ge \prod_{d=0}^{sp-1}(a \gamma^{sp})^{2^d}=(a \gamma^{sp})^{\whK-1},
\EQNY
we have
\xf{
\BQNY
\Pi_n(\whT)\ge (1-a\gamma^{sp})^{\whK} (a \gamma^{sp})^{\whK} \LT(\frac{1}{pn}\RT)^{\whK} 
=e^{\whK\left(\log(1-a\gamma^{sp})+\log(a\gamma^{sp})-\log(pn)\right)},
\EQNY
 and thus, by \eqref{eq:pn},
 \BQNY
-\log(\Pi_n(\whT)) \lesssim \whK(1 + \log_2\whK + \log n)
\lesssim \kan n\vn_n^2,
\EQNY
where the last asymptotics follows from the assumption 
$\whK \lesssim \kan n \vn_n^2/\log n$.} The proof is  complete.
\QED


{\bf Proof of Theorem \ref{Thm:2}:} The proof follows by a verification of
  conditions C1-C4 in Theorem \ref{Thm:M}. For this purpose, 
  we define a sieve 
\BQNY
\mathcal F_n =  \LT\{\lambda \in \mathcal F:  \text{ of the form } \eqref{lambda-b} \text{ with some valid tree partition}  \text{ having at most } k_n \text{ terminal nodes} \RT\},
\EQNY
where $k_n =\lfloor C_k\xf{\kan} n\vn_n^2/\log n\rfloor$, with $\kappa_n$ defined in \eqref{eq:kappan} and some large $C_k$ to be determined in the verification of C4 below.

First note that  $\kan n \vn_n^2\to\IF$ by the first condition on $\delta_1$ given in \eqref{eq:Ass1}.

\underline{Verification of C1:} It follows from Lemma \ref{Lem:test1} that,  
for every $\vn>0$ and every function $\lambda_1:  \mathcal X \mapsto \R_+$ such that $\norm{\lambda_1-\lambda_0}_{1,n}>\vn$, 
there exists a test function $\phi_{\lambda_1}$ 
satisfying, 
\BQNY
P_{\lambda_0}^{(n)} \phi_{\lambda_1} \le  e^{-\xf{\kan} n    \vn \wedge \vn^2 }
\EQNY
and 
\BQNY
\sup_{\lambda: \norm{\lambda-\lambda_1}_{1,n}\le \frac{1}{4} \vn } P_{\lambda}^{(n)} (1- \phi_{\lambda_1} ) \le   e^{-\xf{\kan} n   \vn \wedge \vn^2}.
\EQNY

\underline{Verification of C2:} It follows that
\BQNY
&&\mathcal N(\xi \vn/2, \mathcal F_n \cap \{\lambda\in \mathcal F: \norm{\lambda-\lambda_0}_{1,n}<2\vn\}, \norm{\cdot}_{1,n} ) \\
&&\le \sum_{K=1}^{k_n} \sum_{\lp{\mathcal T_K}\in \mathcal V_K}   \mathcal N(\xi\vn/2, \{\lambda\in \mathcal F_{\mathcal T_K}: \norm{\lambda-\lambda_0}_{1,n}<2\vn\}, \norm{\cdot}_{1,n} ),
\EQNY
where \lp{the second summation is taken over all valid tree partitions in $\mathcal V_K$ and}
\BQNY
\mathcal F_{\mathcal T_K}:=\LT\{\lambda: \lambda(\vk x) =\sum_{t=1}^K\lambda_t I_{(\vk{x}\in \mathcal{A}_t)}, \vk \lambda =(\lambda_1, \ldots,\lambda_K)\in \R_+^K\RT\} 
\EQNY
is a collection of tree-structured \lp{functions} with a fixed tree partition $\mathcal T_K=\{ \mathcal{A}_t\}_{t=1}^K$.
Further bounds are obtained by enlarging the set $ \{\lambda\in \mathcal F_{\mathcal T_K}: \norm{\lambda-\lambda_0}_{1,n}<2\vn\}$ and using a corresponding semimetric larger than $\norm{\cdot}_{1,n}$. \xf{In fact, we know that for $f$ being a projection from  $(\mathcal{X},d)$ to $(\mathcal{Y},r)$ such that  $r(f(x_1),f(x_2))\geq a d(x_1,x_2)$ with some $a>0$, we have that $\mathcal N(\vp,A,d)\leq \mathcal N(a\vp,B,r)$ holds for any $A\subseteq\mathcal{X}$ such that $f(A)\subseteq B$.} Some calculations will be done below for this purpose.

Consider   a function $\lambda(\vk{x})=\sum_{t=1}^K \lambda_t I_{(\vk{x}\in\mathcal A_t)}\in \mathcal F_{\mathcal T_K}$. 
We have
\COM{ 
\BQNY
\norm{\lambda-\lambda_0}_{1,n} &=& \frac{1}{n}\sum_{i=1}^n v_i \abs{\lambda(\vk{x}_i) - \lambda_0(\vk{x}_i)}\\
&=& \frac{1}{n} \sum_{t=1} ^ K \LT (\sum_{i:\vk{x}_i \in \mathcal A_t}v_i \abs{\lambda_t - \lambda_0(x_i)}\RT)\\
&\ge& \frac{1}{n}\sum_{t=1}^K \LT(  \abs{\sum_{i:\vk{x}_i \in \mathcal A_t}v_i\lambda_t - \sum_{i:\vk{x}_i \in \mathcal A_t}v_i\lambda_0(\vk{x}_i)}\RT)\\
 &=& \frac{1}{n}\sum_{t=1}^K \LT(\sum_{i:\vk{x}_i \in \mathcal A_t}v_i \abs{\lambda_t - \sum_{i:\vk{x}_i \in \mathcal A_t}\frac{v_i}{\sum_{i:\vk{x}_i \in \mathcal A_t}v_i}\lambda_0(x_i)}\RT) 
\EQNY} 
\xf{ 
\BQNY\norm{\lambda-\lambda_0}_{1,n} &\geq& \frac{v_0}{n}\sum_{i=1}^n \abs{\lambda(\vk{x}_i) - \lambda_0(\vk{x}_i)}\\
&=& \frac{v_0}{n}\sum_{t=1}^K \LT( \sum_{\lp{i:}\vk{x}_i \in \mathcal A_t}\abs{\lambda_t - \lambda_0(x_i)}\RT)\\
&\ge& \frac{v_0}{n} \sum_{t=1}^K \abs{\mathcal{A}_t} \abs{\lambda_t - \lambda_{0,t}^{\mathcal{T}_K}},
\EQNY
} where $\lambda_{0,t}^{\mathcal{T}_K}= \sum_{\lp{i:}\vk{x}_i \in \mathcal A_t} \lambda_0(\vk{x}_i) /\abs{\mathcal A_t}.$
Since $\mathcal{T}_K$ is a valid tree, 
we conclude that  
\BQN\label{eq:lamlam}
\norm{\lambda-\lambda_0}_{1,n}\ge \frac{v_0}{n}   \sum_{t=1}^K \abs{\lambda_t -\lambda_{0,t}^{\mathcal{T}_K}} =  \frac{v_0}{n}    \norm{\vk{\lambda}-\vk{\lambda}_0^{\mathcal T_K}}_1,
\EQN
where $\vk\lambda_0^{\mathcal T_k}=(\lambda_{0,1}^{\mathcal T_K},\ldots, \lambda_{0,K}^{\mathcal T_K})$. This implies that
\BQN\label{eq:FTK1}
\{\lambda\in \mathcal F_{\mathcal T_K}: \norm{\lambda-\lambda_0}_{1,n}<2\vn\} \subseteq \{\lambda\in \mathcal F_{\mathcal T_K}: \norm{\vk\lambda-\vk\lambda_0^{\mathcal T_K}}_{1}<2v_0^{-1}   n \vn\}.
\EQN
\xf{Similarly, for any $\lambda_i\in \mathcal F_{\mathcal T_K},  i=1,2$, 
\BQN\label{eq:FTK2}
\norm{\lambda_1-\lambda_2}_{1,n}\leq \norm{\vk\lambda_1-\vk\lambda_2}_1.
\EQN}
Therefore, from \eqref{eq:FTK1}-\eqref{eq:FTK2} we obtain that 
\BQNY
&&\mathcal N(\xi\vn/2, \{\lambda\in \mathcal F_{\mathcal T_K}: \norm{\lambda-\lambda_0}_{1,n}<2\vn\}, \norm{\cdot}_{1,n} )\\
&&\le \mathcal N(\xi\vn/2, \{\vk \lambda\in \R^K_+: \norm{\vk\lambda-\vk\lambda_0^{\mathcal T_K}}_{1}<2 v_0^{-1}   n \vn\}, \norm{\cdot}_{1} )\le  \LT(\frac{12n}{\xi  v_0}\RT)^K,
\EQNY
where in the last inequality we applied  Proposition C.2 of \cite{ghosal2017fundamentals}.
Next, using Lemma \ref{lem:nTK} we have
\BQNY
\mathcal N(\xi \vn/2, \mathcal F_n \cap \{\lambda\in \mathcal F: \norm{\lambda-\lambda_0}_{1,n}<2\vn\}, \norm{\cdot}_{1,n} ) &\le& \sum_{K=1}^{k_n} \Delta(\mathcal V_K) \LT(\frac{12n}{\xi   v_0}\RT)^K \\
&\le&  \sum_{K=1}^{k_n} \frac{p^{K-1} n!(K-1)!}{(n-K+1)!} \LT(\frac{12 n}{\xi   v_0}\RT)^{K}.
\EQNY
It is noted that $\frac{ n!(K-1)!}{(n-K+1)!}
\le n^K K^K,
$
 a further upper bound is given as 
\BQNY
\sum_{K=1}^{k_n}   \LT(\frac{12 n^2 p k_n}{\xi   v_0}\RT)^{K}\le   \LT(\frac{12 n^2 p k_n}{\xi   v_0}\RT)^{k_n+1}.
\EQNY
Consequently, 
\BQNY
\log \mathcal N(\xi\vn/2, \mathcal F_n \cap \{\lambda\in \mathcal F: \norm{\lambda-\lambda_0}_{1,n}<2\vn\}, \norm{\cdot}_{1,n} )  \le  (k_n+1) \log \LT(12/(\xi v_0) n^2 k_n p\RT).
\EQNY
Noting $k_n =\lfloor C_k \kan n\vn_n^2/\log n\rfloor \asymp C_k\kan n^{\frac{p}{2 \alpha+p}}$, then by \lp{the assumption in \eqref{eq:pn} and the last condition in \eqref{eq:Ass1},} we conclude that
condition C2 in Theorem \ref{Thm:M} is valid.


\underline{Verification of C3:} By Remarks \ref{Rem:CC}(b), it is sufficient to consider the following set,
\BQN\label{eq:Bn2lambda}
 \ \ \ \ \widehat B_{n,2}(\lambda_0, \vn)= \LT\{ \lambda\in \mathcal F: \sum_{i=1}^n K(p_{\lambda_0(\vk x_i)v_i}, p_{\lambda(\vk x_i)v_i}) \le 2\kan  n \vn^2,  \sum_{i=1}^n V_{2,0}(p_{\lambda_0(\vk x_i)v_i}, p_{\lambda(\vk x_i)v_i})\le  4\kan n\vn^2 \RT\},
 \EQN 
and show that,  for large enough $n,$
\BQN \label{eq:PBc}
\Pi_n(   \widehat B_{2,n}(\lambda_0,\vn_n)) \ge e^{-\bar C \kan n\vn_n^2}
\EQN 
holds for some $\bar C>0$. We establish \eqref{eq:PBc} by finding lower bounds for the prior probability, using all step functions supported on a single good $k$-$d$ tree partition. According to Lemma \ref{Lem:RApp}, 
for any valid $k$-$d$ tree partition $\widehat{\mathcal T}=\{ \widehat\Omega_t\}_{t=1}^{\whK}$, $\whK=2^{sp}$, $s\in \N$, there exists a tree-structured step function $\lambda^{\widehat{\mathcal T}}_0$  such that
\BQN\label{eq:lala}
\norm{\lambda_0-\lambda^{\whT}_{0}}_{\IF}\le \norm{\lambda_0}_{\mathcal H_p^\lp{\alpha}} \lp{ U^\lp{\alpha} p^{\lp{\alpha}/2} 2^{-s\alpha} }.
\EQN
We choose the smallest $s^*$ such that the above bound is no larger than $ 2^{-1}(\delta_0\kan)^{1/2}\vp_n$, i.e.,
\COM{
\BQN\label{eq:C2vn}
\norm{\lambda_0}_{\mathcal H_p^\lp{\alpha}} U^\lp{\alpha}  p^{\lp{\alpha}/2} 2^{-s\alpha}\le  2^{-1}(\delta_0\kan)^{1/2}\vp_n.
\EQN
}
\BQN\label{eq:C2vn}
s^*=\min\{s\in\N: \norm{\lambda_0}_{\mathcal H_p^\lp{\alpha}} U^\lp{\alpha}  p^{\lp{\alpha}/2} 2^{-s\alpha} \le  2^{-1}(\delta_0\kan)^{1/2}\vp_n\}.
\EQN
It follows that
\BQNY\label{eq:s-ast}
\frac{1}{\lp{\alpha}} \log_2 \LT(\frac{ 2 \norm{\lambda_0}_{\mathcal H_p^\lp{\alpha}} U^\lp{\alpha}  p^{\lp{\alpha}/2}}{(\delta_0\kan)^{1/2}\vn_n}\RT)
\leq s^* \leq \frac{1}{\lp{\alpha}} \log_2 \LT(\frac{ 2 \norm{\lambda_0}_{\mathcal H_p^\lp{\alpha}} U^\lp{\alpha}  p^{\lp{\alpha}/2}}{(\delta_0\kan)^{1/2}\vn_n}\RT)+1,
\EQNY
and thus
\BQN \label{eq:an}
\LT(\frac{ 2 \norm{\lambda_0}_{\mathcal H_p^\lp{\alpha}} U^\lp{\alpha}  p^{\lp{\alpha}/2}}{(\delta_0\kan)^{1/2} \vn_n}\RT)^{\frac{p}{\lp{\alpha}}} \leq a_n:=2^{s^*p} \leq \LT(\frac{ 2^{\lp{\alpha}+1}\norm{\lambda_0}_{\mathcal H_p^\lp{\alpha}} U^\lp{\alpha}  p^{\lp{\alpha}/2}}{(\delta_0\kan)^{1/2}\vn_n}\RT)^{\frac{p}{\lp{\alpha}}}.
\EQN
Define
\BQNY
\mathcal F_{\whT}=\LT\{\lambda: \lambda(\vk x) =\sum_{t=1}^{a_n}\lambda_t I_{(\vk{x}\in \widehat\Omega_t)}, \vk \lambda =(\lambda_1, \ldots,\lambda_{a_n})\in \R_+^{a_n}\RT\}. 
\EQNY
 For any $\lambda\in \mathcal{F_{\whT}}$, we have
\BQN\label{eq:LL0}
\norm{\lambda-\lambda_0}_{\IF}\le \norm{\lambda_0-\lambda^{\whT}_{0}}_{\IF}+ \norm{\lambda^{\whT}_{0}-\lambda }_{\IF}.
\EQN 
If $\norm{\lambda^{\whT}_{0}-\lambda }_{\IF}=\max_{1\le t\le a_n }|\lambda_t-\lambda^{\whT}_{0,t}|\leq 2^{-1}(\delta_0\kan)^{1/2}\vp_n$, then, by 
\eqref{eq:lala}-\eqref{eq:C2vn} and \eqref{eq:LL0},
 \BQNY
\norm{\lambda-\lambda_0}_{\IF} \le (\delta_0\kan)^{1/2}\vp_n.
 \EQNY
 Furthermore, since $\delta_0\ge4\kan\vp_n^2$ for all large $n$ (by the second condition in \eqref{eq:Ass1}), we have
\BQN\label{eq:lam-lam0}
\norm{\lambda /\lambda_0 -1}_{\IF}\leq (\delta_0^{-1}\kan)^{1/2}\vp_n \le 1/2.
\EQN
Thus, for  any $\lambda\in \mathcal{F_{\whT}}$ satisfying $\max_{1\le t\le a_n } |\lambda_t-\lambda^{\whT}_{0,t}|\leq 2^{-1}(\delta_0\kan)^{1/2}\vp_n$, we have from Lemma \ref{Lem:Ball} that
\begin{align} \label{eq:KV20}
\begin{split}
&\sum_{i=1}^n K(p_{\lambda_0(\vk x_i)v_i}, p_{\lambda(\vk x_i)v_i}) 
\le 2\delta_0^{-1}\sum_{i=1}^n (\lambda(\vk{x}_i)-\lambda_0(\vk{x}_i))^2 \le 2n\kan\vp_n^2,  \\
&\sum_{i=1}^n V_{2,0}(p_{\lambda_0(\vk x_i)v_i}, p_{\lambda(\vk x_i)v_i})\le  4\delta_0^{-1}\sum_{i=1}^n (\lambda(\vk{x}_i)-\lambda_0(\vk{x}_i))^2 \le 4 n\kan\vp_n^2.
\end{split}
\end{align}
Therefore, 
\BQN\label{eq:PiBn2-1}
&&\Pi_n(\widehat B_{n,2}(\lambda_0,\vp_n))\nonumber\\
&&\ge
\Pi_n\biggl(\lambda\in \mathcal F_{\whT}:\sum_{i=1}^n K(p_{\lambda_0(\vk x_i)v_i}, p_{\lambda(\vk x_i)v_i}) \le 2 \kan n \vn_n^2,  \sum_{i=1}^n V_{2,0}(p_{\lambda_0(\vk x_i)v_i}, p_{\lambda(\vk x_i)v_i})\le  4\kan n\vn_n^2, \nonumber\\
&& \ \ \ \ \ \ \ \ \ \ \ \ \ \ \ \ \ \ \ \  \ \ \ \ \ \ \ \ \ \ \ \ \ \ \ \ \ \ \  \ \ \ \ \ \ \ \ \ \ \ \ \ \ \ \ \ \ \ \ \ \ \  \ \ \max_{1\le t\le a_n } |\lambda_t-\lambda^{\whT}_{0,t}|\leq 2^{-1}(\delta_0\kan)^{1/2}\vp_n\biggr)\nonumber\\
&&= \Pi_n(\whT) \Pi_n\LT(\vk\lambda\in \R_+^{a_n}:
\max_{1\le t\le a_n } |\lambda_t-\lambda^{\whT}_{0,t}|\leq 2^{-1}(\delta_0\kan)^{1/2}\vp_n\Big{|} \whT\RT). 
\EQN

\COM{
We lower-bound the prior probability of $\Pi( \widetilde B_{2,n}(\lambda_0,\vn_n))$ by the prior probability of all the regression trees supported on $\whT$ inside this neighborhood, 
\BQNY
&&\Pi(\widetilde B_{2,n}(\lambda_0,\vn_n)) \ge \pi(\whT)  \Pi\LT(\lambda\in \mathcal F_{\whT}: \sum_{i=1}^n K(p_{\lambda_0,i}, p_{\lambda,i}) \le  n \vn_n^2,  \sum_{i=1}^n V_2(p_{\lambda_0,i}, p_{\lambda,i})\le   n\vn_n^2\RT)\\
&&\ \ \ge  \pi(\whT)  \Pi\LT(\lambda\in \mathcal F_{\whT}: \sum_{i=1}^n K(p_{\lambda_0,i}, p_{\lambda,i}) \le  n \vn_n^2,  \sum_{i=1}^n V_2(p_{\lambda_0,i}, p_{\lambda,i})\le   n\vn_n^2, \norm{\lambda-\lambda_0}^2_{2,n}\le \vn_n^2/C_\delta^2 \RT).
\EQNY
Note that, for any $\lambda \in \mathcal F_{\whT}$, it can be expressed as $\lambda(\vk x) = \lambda_{\whT,\vk\lambda}(\vk x)=\sum_{k=1}^{a_n} \lambda_k I_{\whO_k}(\vk x), \forall \vk x \in \mathcal X$. It follows that
\BQN\label{eq:LLTL1}
||\lambda_{\whT,\whB}-\lambda_{\whT,\vk\lambda}||^2_{2,n} =\frac{1}{n}\sum_{k=1}^ {a_n}  \abs{\widehat{\Omega}_k} (\widehat\lambda_k-\lambda_k)^2\le  \abs{\abs{\vk\lambda - \whB}}_2^2.
\EQN
Using the triangle inequality, for any $\lambda\in \mathcal F_{\whT},$
\BQNY
\norm{\lambda-\lambda_0}_{2,n}\le ||\lambda_0-\lambda_{\whT,\whB}||_{2,n}+ ||\lambda_{\whT,\whB}-\lambda_{\whT,\vk\lambda}||_{2,n}
\EQNY 
we have, by \eqref{eq:lala}-\eqref{eq:C2vn} and \eqref{eq:LLTL1}, that 
\BQN \label{eq:LLTL2}
\abs{\abs{\vk\lambda - \whB}}_2  \le  \vn_n/(2C_\delta)  \ \    \Longrightarrow
\ \   
\norm{\lambda-\lambda_0}_{2,n}\le \vn_n/C_\delta.
\EQN
Furthermore, by its definition in Lemma \ref{Lem:RApp} we have 
$$\delta_0 < \widehat \lambda_{k}< \delta_1, \ \  \forall k=1,\ldots, a_n.$$ 
By assumption, we know that $ \vn_n/C_\delta \to 0$ as $n\to\IF$, which, combined with the above inequalities, implies, for large enough $n$ and any $\lambda \in \mathcal F_{\whT}$,
\BQN \label{eq:LLTL3}  \abs{\abs{\vk\lambda - \whB}}_2  \le  \vn_n/(2C_\delta)  \ \    \Longrightarrow
\ \   
\delta_0 < \lambda(\vk x)< \delta_1, \ \ \ \forall \vk x \in \mathcal X.
\EQN
Thus, applying Lemma \ref{Lem:Ball} and using \eqref{eq:LLTL2}-\eqref{eq:LLTL3} and that $\delta_0 < \lambda_0(\vk x)< \delta_1,   \forall \vk x \in \mathcal X$, we derive, for large enough $n$,
\BQN\label{eq:LLKV}   
\abs{\abs{\vk\lambda - \whB}}_2  \le  \vn_n/(2C_\delta)  \ \   \Longrightarrow
\ \  \sum_{i=1}^n K(p_{\lambda_0,i}, p_{\lambda,i}) \le  n \vn^2,  \sum_{i=1}^n V_2(p_{\lambda_0,i}, p_{\lambda,i})\le   n\vn^2,
\EQN
implying that
\BQN \label{eq:BTL}
\Pi(\widetilde B_{2,n}(\lambda_0,\vn_n)) \ge   \pi(\whT)  \Pi\LT(\vk\lambda\in \R_+^{a_n}: \abs{\abs{\vk\lambda - \vk \whB }}_2 \le   \vn_n/(2C_\delta)\RT).
\EQN 
Moreover, we have from \eqref{eq:an} and the assumption \eqref{eq:C1} that
\BQNY
  a_n&\le&  \LT(\frac{3 C_\delta \norm{\lambda_0}_{\mathcal H_p^\lp{\alpha}} U^\lp{\alpha} p^{\lp{\alpha}/2}}{\vn_n}\RT)^{\frac{p}{\lp{\alpha}}}\\
&\lesssim&   n^{\frac{p}{2\lp{\alpha}+p}}= n \vn_n^2/\log n.
\EQNY
Thus, applying Lemma \ref{Lem:k-d-lower} yields that, for some suitable $c_1>0,$
\BQN\label{eq:Tc1}
\pi(\whT) \ge e^{-c_1 n \vn_n^2}.
\EQN
Further, since the components of $\vk \lambda=(\lambda_1,\ldots,\lambda_{a_n})$ are IID gamma distributed with parameters $\alpha,\beta>0$ (in particular, it is a continuous-type random variable)
\BQN
&&\Pi\LT(\vk\lambda\in \R_+^{a_n}: \abs{\abs{\vk\lambda - \vk \whB }}_2 \le  \vn_n /(2C_\delta) \RT) \label{eq:PiLL}\\
&&\ge \inf_{\vk\lambda\in \R_+^{a_n}: \abs{\abs{\vk\lambda - \vk \whB }}_2 \le  \vn_n/(2C_\delta) }\prod_{t=1}^{a_n} \LT(\frac{\beta^{\alpha} {\lambda_{t}}^{\alpha-1} e^{-\beta \lambda_{t}}}{\Gamma(\alpha)}\RT) \text{Vol}\LT(\vk\lambda\in \R_+^{a_n}: \abs{\abs{\vk\lambda - \vk \whB }}_2 \le   \vn_n/(2C_\delta)\RT).\nonumber
\EQN
The volume of a $a_n$-dimensional ball is  given by 
\BQN\label{eq:Vol}
 \text{Vol}\LT(\vk\lambda\in \R_+^{a_n}: \abs{\abs{\vk\lambda - \vk \whB }}_2 \le \vn_n /(2C_\delta)  \RT) = \frac{\pi^{a_n/2}}{\Gamma(a_n/2+1)} \LT(\vn_n/(2C_\delta)  \RT)^{a_n}.
\EQN 
We define $\delta_{0,1}= \delta_0 I_{(\alpha\ge 1)} +\delta_1 I_{(\alpha<1)}$. 
Then, by \eqref{eq:LLTL3}, \eqref{eq:BTL}-\eqref{eq:Vol} we obtain 
\BQN\label{neg-ineq}
\Pi(\widetilde B_n(\lambda_0,\vn_n)) \gtrsim  e^{-c_1 n \vn_n^2} \frac{C_1^{a_n} \delta_{0,1}^{a_n(\alpha-1)}e^{-\beta \delta_1 a_n}}{\Gamma(a_n/2+1)}   C_\delta^{-a_n} \vn_n^{a_n},
\EQN
with some constant $C_1>0.$ We know from Theorem 1.6 in \cite{batir2008inequalities} that $\Gamma(x+1)<\sqrt{2\pi (x+e^2/(2\pi))} x^x, x\ge 1$. Then, we get the following lower bound
\BQNY
&& e^{-c_1 n \vn_n^2} C_1^{a_n} \delta_{0,1}^{a_n(\alpha-1)}e^{-\beta \delta_1 a_n}  (2\pi)^{-1/2} (a_n/2+e^2/(2\pi))^{-1/2} (a_n/2)^{-a_n/2}   C_\delta^{-a_n} \vn_n^{a_n}\\
&&\ge C_2 e^{-c_1 n \vn_n^2}  C_1^{a_n} \delta_{0,1}^{a_n(\alpha-1)}e^{-\beta \delta_1 a_n}  (a_n/2+e^2/(2\pi))^{-1/2} (a_n/2)^{-a_n/2}   C_\delta^{-a_n} \vn_n^{a_n},
\EQNY
for some $C_2>0.$
Thus,
\BQNY
&&\log \Pi(\widetilde B_n(\lambda_0,\vn_n)) \\
&&\gtrsim \log C_2-c_1 n\vn_n^2+\log C_1 a_n + \log \delta_{0,1}  (\alpha-1) a_n -\beta \delta_1 a_n \\
&&\ \ -\frac{1}{2}\log (a_n/2+e^2/(2\pi)) -\frac{1}{2} a_n \log(a_n/2) -  \log C_\delta a_n  +\log \vn_n a_n.
\EQNY
} 
Next, we have from \eqref{eq:an} and condition \eqref{eq:Ass3} that
\BQN \label{eq:ann}
  a_n \le  \LT(\frac{ 2^{\lp{\alpha}+1}\norm{\lambda_0}_{\mathcal H_p^\lp{\alpha}} U^\lp{\alpha}  p^{\lp{\alpha}/2}}{(\delta_0\kan)^{1/2}\vn_n}\RT)^{\frac{p}{\lp{\alpha}}} \lesssim \kan n \vn_n^2/\log n.
\EQN 
Applying Lemma \ref{Lem:k-d-lower} yields that, for some suitable $\underline{C}>0,$
\BQN \label{eq:Tc1}
\Pi_n(\whT) \ge e^{-\underline{C} \kan n \vn_n^2}.
\EQN
Moreover, by \eqref{eq:lam-lam0} 
$$
\frac12 (\delta_0\kan)^{1/2}\vp_n=\frac12 \delta_0(\delta_0^{-1}\kan)^{1/2}\vp_n \le \frac14\delta_0  \le \frac14\delta_1. 
$$
This, together with the first two conditions in \eqref{eq:Ass1},  \eqref{eq:Ass2} and \eqref{eq:ann}, gives
\begin{align}\label{eq:PinC}
\begin{split}
&\Pi_n\LT(\vk\lambda\in \R_+^{a_n}:
\max_{1\le t\le a_n } |\lambda_t-\lambda^{\whT}_{0,t}|\leq 2^{-1}(\delta_0\kan)^{1/2}\vp_n\Big{|} \whT\RT)\\
&\ge \LT(\inf_{3\delta_0/4\le x \le 5\delta_1/4}  \pi(x) \RT)^{a_n}\LT((\delta_0\kan)^{1/2}\vp_n \RT)^{a_n}\ge  e^{-C^* \kan n \vn_n^2},
\end{split}
\end{align}
with some large $C^*>0.$ Thus, \eqref{eq:PBc} is established by inserting  \eqref{eq:Tc1} and \eqref{eq:PinC} into \eqref{eq:PiBn2-1}.

\COM{ 
Next, recall that
\BQNY
&&\vn_n=n^{-\lp{\alpha}/(2\lp{\alpha}+p)} (\log n)^{1/2},\\
&&\log\vn_n=-\lp{\alpha}/(2\lp{\alpha}+p) \log n +\frac{1}{2} \log(\log n),\\
&&n \vn_n^2=n^{p/(2\lp{\alpha}+p)} \log n.
\EQNY 
By the assumptions on $\delta_0, \delta_1, p$, we conclude that \eqref{eq:PBc} holds with some large enough $\bar C>0$.


\xf{
where the last inequality follows that, the density function of Gamma distribution $\Gamma(\alpha,\beta)$ gets maximum value at $(\alpha-1)/\beta I_{\alpha>1}$. Consequently, in order to get \eqref{eq:Bn2}, we only need
\BQNY
-\log(\delta_0\kan\vp_n^2) \lesssim \log n \ \ and \ \
\norm{\lambda_0}_{\mathcal{H}_p^{\lp{\alpha}}} p^{\lp{\alpha}/2}+\delta_0+(\delta_0\kan)^{1/2}\vp_n \lesssim \log n.
\EQNY
In summary, we need the following bounds:
\BQNY
\norm{\lambda_0}_{\mathcal{H}_p^{\lp{\alpha}}} p^{\lp{\alpha}/2} \lesssim \log n, \\
\delta_0^{-1}\LT(\norm{\lambda_0}_{\mathcal{H}_p^{\lp{\alpha}}}^2 p^{\lp{\alpha}}\RT)^{3/2+\lp{\alpha}/p} =o(\log n),
\EQNY
where the last condition follows from the requirement that $\widehat{K}=a_n=2^{s^*v}\lesssim n\kan \vp_n^2/\log n$.
It is worth to note that $\delta_0$ should not be too small as $\kan\vp_n^2$, on the contrary, the last inequality requires at least $\log^{-1} n =o(\delta_0).$
}

}


\underline{Verification of C4:}  It follows from \eqref{eq:p_K_upp} that
$$
\Pi_n(\mathcal F \setminus \mathcal F_n)\le  \Pi_n(K>k_n)\le  
e^{-2a_0 (k_n-1)\log (2k_n-1)},
$$
which  ensures that C4  in Theorem \ref{Thm:M} holds for a sufficiently large chosen $C_k$ for $k_n= \lfloor C_k \kan n\vn_n^2/\log n\rfloor$ such that $2a_0(p/(2\alpha+p)-\alpha_1) C_k>\bar C+2$. The proof is complete. \QED

{\bf Proof of Theorem \ref{Thm:OF}:} The proof follows using  similar arguments as for \eqref{eq:ThetaTheta} in the proof of    Theorem \ref{Thm:M}. Specifically, we define, for
 some small  $D>0$,  
$$
A_n =\LT\{ \int \frac{p_\lambda^{(n)}(\vk N)}{p_{\lambda_0}^{(n)}(\vk N)}d \Pi(\lambda) > \Pi_n(\widehat{B}_{n,2}(\lambda_0, \vn_n)) e^{-(2+D)\kan n\vn_n^2}\RT\},
$$ where $\widehat{B}_{n,2}(\lambda_0, \vn_n)$ is  defined \lj{as} in \eqref{eq:Bn2lambda}.
It is derived that
\BQNY
&&E^{(n)}_{\lambda_0}\LT( \Pi_n (K>C_0 n^{p/(2\lp{\alpha}+p)}| \vk N) \RT)\\
&&\le E^{(n)}_{\lambda_0} \LT(\Pi_n (K>C_0 n^{p/(2\lp{\alpha}+p)}| \vk N) I_{A_n^c}\RT)+ E^{(n)}_{\lambda_0} \LT(\Pi_n (K>C_0 n^{p/(2\lp{\alpha}+p)}| \vk N) I_{A_n}\RT)\\
&&\le P^{(n)}_{\lambda_0} (A_n^c) +  \frac{e^{(2+D)\kan n\vn_n^2} }{\Pi_n(\widehat{B}_{n,2}(\lambda_0, \vn_n)) } \Pi_n (K>C_0 n^{p/(2\lp{\alpha}+p)}) .
\EQNY
By Lemma \ref{lem:PDn} and the fact that $\kan n\vn_n^2\to\infty$, the first term tends to 0. Furthermore, \COM{due to the fact that $\kan \le 1/640$, the second term is upper bounded by
\BQNY
 \frac{\Pi_n (K>640C_0 \kan n^{p/(2\lp{\alpha}+p)})}{\Pi_n(\widehat{B}_{n,2}(\lambda_0, \vn_n)) } e^{(2+D)\kan n\vn_n^2}.
\EQNY
Thus, it follows  from \eqref{eq:p_K_upp}, \eqref{eq:PBc} and \lj{the assumption $\log(\delta_1^{-1}n\vn_n^2)\gtrsim \log n$} that the second term converges to 0 for some large enough $C_0>0$.}
it follows  from \eqref{eq:p_K_upp} and \eqref{eq:PBc} that the second term converges to 0 for some large enough $C_0>0$. The proof is complete. \QED

\COM{  

\section{$\lambda_0$ as a step function} 
We follow the idea of \cite{van2017bayesian}.
Suppose $\lambda_0$ is a step function supported on an axes-paralleled partition $\{\Omega_k^0\}_{k=1}^{K_0}$ (intervals in univariate case), i.e.,
\BQN\label{lambda-O}
\lambda_0(\vk{x}_i)=\sum_{k=1}^{K_0}\lambda_k^0 I_{(\vk{x}_i\in \Omega_k^0)}.
\EQN
 We assume that the partition $\{\Omega_k^0\}_{k=1}^{K_0}$ is minimal, meaning that $\lambda_0$ cannot be represented with a smaller partition (with less than $K_0$ pieces).

For such a step function $\lambda_0$, we define its {\it complexity} as the smallest $K$ such that there exists a partition  $\{\Omega_k\}_{k=1}^{K}\in
\mathcal F(\mathcal V_K)$ with $K$ cells (see \eqref{eq:FK2}), for which the step function $\lambda(\vk{x}_i)=\sum_{k=1}^{K}\lambda_k I_{(\vk{x}_i\in \Omega_k)}\in \mathcal F_K$ can approximate $\lambda_0$ without any error. 
This complexity number, denoted by $K_{\lambda_0}$, depends on the true number of steps $K_0$, the diameter of the intervals $\{\Omega^0_k\}_{k=1}^{K_0}$, and the number of covariates $p$, we denote the corresponding tree partition as $\{\widehat \Omega_k\}_{k=1}^{K_{\lambda_0}}$. Under our assuption that tree partitions are obtained by using the data $\{\vk x_i\}_{i=1}^n$, we shall require that every  boundary segment of the partition $\{\Omega_k^o\}_{k=1}^{K_{0}}$ should include at least one data point and in this case $K_{\lambda_0}=K_0$, otherwise, $K_{\lambda_0}=\IF$ which is excluded in the current setup. In this case, actually $\{\widehat \Omega_k\}_{k=1}^{K_{\lambda_0}}=\{\Omega^0_k\}_{k=1}^{K_0}$. [can this be relaxed?]

The following theorem is analogous to the Theorem 3.1 in \cite{van2017bayesian}.

\BT \label{Thm:1}
Let $\lambda_0: \mathcal X \mapsto \R_+$, satisfying $0<\delta_0=\inf _{\vk{x}\in \mathcal X } \lambda_0(\vk{x})\le \sup_{\vk{x}\in  \mathcal X } \lambda_0(\vk{x})=\delta_1<\IF$, be a step function with $K_0$ steps, where $K_0$ is unknown.  Denote by $\mathcal F$ the set of all tree type functions with a valid partition, equipped with CMG-like tree prior  \eqref{eq:pk2} and $\pi(\lambda)$ in \eqref{eq:p_lambda}.
 Assume $0<v_0\le\min_{i=1}^n v_i\le 1$ for all $n$, $\delta_0\gtrsim 1/ \log n$, $\delta_1\lesssim \log n$, $p \lesssim n^\rho$ for some $\rho>0$,  and $K_{\lambda_0}\lesssim \log(n/K_{\lambda_0})^{2\beta}$ for any $\beta>1/2.$ Then, we have
\BQNY
\Pi\LT(\lambda\in\mathcal F: \norm{\lambda-\lambda_0}_{1,n}\ge M_n \vn_n | \vk N \RT)\to 0
\EQNY
in $\pp_{\lambda_0}^{(n)}$-probability as  $n\to \IF$, for any $M_n\to \IF,$ with $\vn_n=n^{-1/2} \sqrt{K_{\lambda_0} \log^{2\beta}(n/K_{\lambda_0})}$.
\ET
\begin{remark}
Relaxing condition on $K_{\lambda_0}$ is possible, but the result should hold with slower rate. For example, if $K_{\lambda_0}\le n^{1-2\beta}$ for some $1/3<\beta<1/2$, then result holds with $\vn_n=n^{-\beta} \sqrt{K_{\lambda_0} \log(n/K_{\lambda_0})}$.
\end{remark}


\section{Proof of Theorem  \ref{Thm:1}}

\COM{ 
\begin{itemize}
\item[C1:] An entropy condition holds that
\BQNY
\sup_{\vn>\vn_n} \log \NN(\vn/2, \mathcal G_n \cap \{\lambda\in \mathcal F: \norm{\lambda-\lambda_0}_{1,n}<\vn\}, \norm{\cdot}_{1,n} ) \lesssim n \vn_n^2
\EQNY
for $\{\mathcal G_n\}_{n\ge 1}$ an increasing sequence of approximating sieve (to be determined later).

\item[C2:] The prior puts enough mass around the true parameter, i.e.,
\BQNY
\Pi(B_n(\lambda_0,\vn_n)) \gtrsim e^{-c n\vn_n^2}
\EQNY
for some $c>0$.

\item[C3:] Prior decay rate condition
\BQNY
\frac{\Pi(\mathcal F \setminus \mathcal G_n) }{\Pi(B_n(\lambda_0,\vn_n)) }= o\LT(e^{-2 n \vn_n^2}\RT).
\EQNY

\end{itemize} Now we are ready to verify conditions C1-C3. 
}
Similarly as before, we need to prove C1-C3.
The proof is similar to the above case,  see also \cite{van2017bayesian}. 

We define
\BQNY
\mathcal G_n = \cup_{K=1}^{k_n} \mathcal F_K,
\EQNY
with $k_n =\lfloor C_k n\vn_n^2/\log(n/K_{\lambda_0})\rfloor  \varpropto   K_{\lambda_0}\log^{2\beta-1}(n/K_{\lambda_0})$ for some large enough $C_k$ determined in the proof of C3 below.


{\bf Proof of C1:} 
\COM{
We have
\BQNY
\mathcal N(\vn/2, \mathcal G_n \cap \{\lambda\in \mathcal F: \norm{\lambda-\lambda_0}_{1,n}<\vn\}, \norm{\cdot}_{1,n} ) \le \sum_{K=1}^{k_n} \mathcal N(\vn/2, \{\lambda\in \mathcal F_K: \norm{\lambda-\lambda_0}_{1,n}<\vn\}, \norm{\cdot}_{1,n} ).
\EQNY
Further bounds are obtained by enlarging the set $ \{\lambda\in \mathcal F_K: \norm{\lambda-\lambda_0}_{1,n}<\vn\}$ and using a corresponding larger metric than $\norm{\cdot}_{1,n}$. We do some calculations below.

We consider the space $\mathcal F_K$ and  $\lambda(x)=\sum_{t=1}^K \lambda_t I_{(x\in\mathcal A_t)}.$ It is calculated that
\BQNY
\norm{\lambda-\lambda_0}_{1,n} &=& \frac{1}{n}\sum_{i=1}^n v_i \abs{\lambda(x_i) - \lambda_0(x_i)}\\
&=& \frac{1}{n}\sum_{t=1}^K \LT( \sum_{i:x_i \in \mathcal A_t}v_i \abs{\lambda_t - \lambda_0(x_i)}\RT)\\
&\ge& \frac{1}{n}\sum_{t=1}^K \LT(  \abs{\sum_{i:x_i \in \mathcal A_t}v_i\lambda_t - \sum_{i:x_i \in \mathcal A_t}v_i\lambda_0(x_i)}\RT)\\
 &=& \frac{1}{K}\sum_{t=1}^K \LT( \frac{K}{n}\sum_{i:x_i \in \mathcal A_t}v_i \abs{\lambda_t - \sum_{i:x_i \in \mathcal A_t}\frac{v_i}{\sum_{i:x_i \in \mathcal A_t}v_i}\lambda_0(x_i)}\RT) 
\EQNY
Note that  $\abs{\mathcal A_t} = n/K$ and $\min_{i=1}^n v_i >v_0$. Further, define  
$\lambda_{0,t}=\sum_{i:x_i \in \mathcal A_t}\frac{v_i}{\sum_{i:x_i \in \mathcal A_t}v_i}\lambda_0(x_i)$. We conclude that  
\BQNY
\norm{\lambda-\lambda_0}_{1,n}\ge \frac{v_0}{K} \sum_{t=1}^K \abs{\lambda_t -\lambda_{0,t}} = \frac{v_0}{K} \abs{\abs{\vk\lambda-\vk\lambda_0}}_1,
\EQNY
where $\vk\lambda_0=(\lambda_{0,1},\ldots, \lambda_{0,K})$, which means that
\BQNY
\{\lambda\in \mathcal F_K: \norm{\lambda-\lambda_0}_{1,n}<\vn\} \subseteq \{\lambda\in \mathcal F_K: ||\vk\lambda-\vk\lambda_0||_{1}<v_0^{-1} K \vn\}.
\EQNY
Moreover, since for any $\lambda\in \mathcal F_K,$ using similar calculations as before,
\BQNY
||\lambda||_{1,n}=\frac{1}{n}\sum_{i=1}^nv_i \lambda(x_i)\le \frac{1}{K} ||\vk\lambda||_{1},
\EQNY
we have 
\BQNY
 \{\lambda\in \mathcal F_K: ||\vk\lambda||_{1}< K \vn/2\} \subseteq \{\lambda\in \mathcal F_K: ||\lambda||_{1,n}<\vn/2\}
\EQNY
It then follows  that 
\BQNY
\mathcal N(\vn/2, \{\lambda\in \mathcal F_K: \norm{\lambda-\lambda_0}_{1,n}<\vn\}, \norm{\cdot}_{1,n} )&\le& \mathcal N(K\vn/2, \{\vk \lambda\in \R^K_+: ||\vk\lambda-\vk\lambda_0||_{1}<v_0^{-1}K \vn\}, \norm{\cdot}_{1} )\\
&\le & \LT(\frac{6}{v_0}\RT)^K,
\EQNY
where in the last inequality we applied  Proposition C.2 of \cite{ghosal2017fundamentals}.
}
The same arguments as in the Holder continuous case, we have 
\BQNY
\log\mathcal N(\vn/2, \mathcal G_n \cap \{\lambda\in \mathcal F: \norm{\lambda-\lambda_0}_{1,n}<\vn\}, \norm{\cdot}_{1,n} ) \le   (k_n+1) \log(Cn^2 k_n p).
\EQNY
Therefore, condition  C1 is valid for the chosen $k_n$ [need to figure out the speed of $K_{\lambda_0}$ and $p$ later].

{\bf Proof of C2:} As a lower bound, we consider the tree partition $\whT=\{\widehat \Omega_k\}_{k=1}^{K_{\lambda_0}}$ and associated class of step functions. We have [note that we could think of $K_{\lambda_0}=K_0$]
\BQNY
\Pi(B_n(\lambda_0,\vn_n))& \ge& \pi(\whT)  \Pi(\lambda\in \mathcal F_{K_{\lambda_0}}: K_n(p_{\lambda_0}, p_{\lambda}) \vee V_{2,n}(p_{\lambda_0}, p_{\lambda})\le \vn_n^2)\\
&\ge& \pi(\whT)  \Pi(\lambda\in \mathcal F_{K_{\lambda_0}}: K_n(p_{\lambda_0}, p_{\lambda}) \vee V_{2,n}(p_{\lambda_0}, p_{\lambda})\le \vn_n^2, \norm{\lambda-\lambda_0}^2_{2,n}\le \vn_n^2/C_\delta^2 ),
\EQNY
where $C_{\delta}^2=4 ((\delta_1+\delta_1^2)/(\delta_0v_0)^2+1)$. 
Next note that 
$$
\norm{\lambda-\lambda_0}^2_{2,n} \le \abs{\abs{\vk\lambda - \vk \lambda_0^{\text{ext}}}}_2^2,
$$
where $\vk \lambda_0^{\text{ext}}\in \R_+^{K_{\lambda_0}}$ is an extended version of $\vk \lambda_0\in \R_+^{K_{0}}$, containing the coefficients for $\lambda_0$ expressed as a step function on the partition $\{\mathcal A_k\}_{k=1}^{K_{\lambda_0}}$. Then
$$
\norm{\lambda-\lambda_0}_{2,n}\le  \vn_n^2/C_\delta^2  \ \ \  \Leftarrow   \ \ \  \abs{\abs{\vk\lambda - \vk \lambda_0^{\text{ext}}}}_2^2 \le     \vn_n^2/C^2_\delta.
$$
By the assumption, we know that $ \vn_n^2/C^2_\delta \to 0$ as $n\to\IF$, and thus by Lemma \ref{Lem:Ball}, we derive, for large enough $n$,
\BQNY
\Pi(B_n(\lambda_0,\vn_n)) \ge  \pi_K(K_{\lambda_0})    \Pi(\vk\lambda\in \R_+^{K_{\lambda_0}}: \abs{\abs{\vk\lambda - \vk \lambda_0^{\text{ext}}}}_2^2 \le  \vn_n^2/C^2_\delta).
\EQNY
Now since the components of $\vk \lambda$ are iid gamma distributed with parameters $\alpha,\beta>0$ (in particular, it is a continuous-type random variable)
\BQNY
&& \Pi(\vk\lambda\in \R_+^{K_{\lambda_0}}: \abs{\abs{\vk\lambda - \vk \lambda_0^{\text{ext}}}}_2^2 \le   \vn_n^2/C^2_\delta) \\
&&\ge \inf_{\vk\lambda\in \R_+^{K_{\lambda_0}}: \abs{\abs{\vk\lambda - \vk \lambda_0^{\text{ext}}}}_2^2 \le  \vn_n^2/C^2_\delta}\prod_{t=1}^{K_{\lambda_0}} \LT(\frac{\beta^{\alpha} {\lambda_{t}}^{\alpha-1} e^{-\beta \lambda_{t}}}{\Gamma(\alpha)}\RT) \text{Vol}\LT(\vk\lambda\in \R_+^{K_{\lambda_0}}: \abs{\abs{\vk\lambda - \vk \lambda_0^{\text{ext}}}}_2^2 \le   \vn_n^2/C^2_\delta\RT).
\EQNY
The first term is roughly ``a constant" (so will not contribute much to the rate)
\BQN\label{eq:dens0}
\prod_{t=1}^{K_{\lambda_0}} \LT(\frac{\beta^{\alpha} {(\lambda^{\text{ext}}_{0,t}})^{\alpha-1} e^{-\beta \lambda^{\text{ext}}_{0,t}}}{\Gamma(\alpha)}\RT) 
\EQN
The volume of a $K_{\lambda_0}$-dimensional ball is  (from Wikipedia)
\BQNY
 \text{Vol}\LT(\vk\lambda\in \R_+^{K_{\lambda_0}}: \abs{\abs{\vk\lambda - \vk \lambda_0^{\text{ext}}}}_2^2 \le  \vn_n^2/C^2_\delta\RT) = \frac{\pi^{K_{\lambda_0}/2}}{\Gamma(K_{\lambda_0}/2+1)} \LT(  \vn_n/C_\delta \RT)^{K_{\lambda_0}}.
\EQNY
\COM{ 
Assume for the moment, all the quantities which do not depend on $n$ are constants. 
Then, with some constant $C_{K_{\lambda_0}},$
\BQNY
\log \Pi(B_n(\lambda_0,\vn_n)) \ge C_{K_{\lambda_0}}+  {K_{\lambda_0}} \log \vn_n \gtrsim -c n \vn_n^2
\EQNY
holds for some large constant $c>0,$ by the definition of $\vn_n$, implies condition C2.

If we want to see how the parameters of the real $\lambda_0$ are allowed in comparison with $n$, we need to keep track of all the terms characterizing $\lambda_0$,  including $\delta_0, \delta_1, K_{\lambda_0}$.
}
We define $\delta_{0,1}= \delta_0 I_{(\alpha\ge 1)} +\delta_1 I_{(\alpha<1)}$.
Putting the above together we get a lower bound of the following form
\BQNY
\Pi(B_n(\lambda_0,\vn_n)) \gtrsim  \pi(\whT) \frac{C_1^{K_{\lambda_0}} \delta_{0,1}^{K_{\lambda_0}(\alpha-1)}e^{-\beta \delta_1 K_{\lambda_0}}}{\Gamma(K_{\lambda_0}/2+1)}   C_\delta^{-K_{\lambda_0} } \vn_n^{K_{\lambda_0}},
\EQNY
with some constant $C_1>0.$ We know from Theorem 1.6 in \cite{batir2008inequalities} that $\Gamma(x+1)<\sqrt{2\pi (x+e^2/(2\pi))} x^x e^{-x}, x\ge 1$. Further, by the first formula of \eqref{eq:p_K_upp},
\BQNY
\pi(\whT) \ge (a(1-a\gamma))^{K_{\lambda_0}} \gamma ^{K_{\lambda_0}^2} (np)^{-K_{\lambda_0}}.
\EQNY
Thus, we get 
\BQNY
&&\pi(\whT) C_1^{K_{\lambda_0}} \delta_{0,1}^{K_{\lambda_0}(\alpha-1)}e^{-\beta \delta_1 K_{\lambda_0}} (2\pi)^{-1/2} (K_{\lambda_0}/2+e^2/(2\pi))^{-1/2} (K_{\lambda_0}/2)^{-K_{\lambda_0}/2} e^{K_{\lambda_0}/2}  C_\delta^{-K_{\lambda_0}} \vn_n^{K_{\lambda_0}}\\
&&\ge C_3 e^{-c_1 K_{\lambda_0}^2} e^{-K_{\lambda_0} \log(np)}  C_2^{K_{\lambda_0}} \delta_{0,1}^{K_{\lambda_0}(\alpha-1)}e^{-\beta \delta_1 K_{\lambda_0}}  (K_{\lambda_0}/2+e^2/(2\pi))^{-1/2} (K_{\lambda_0} )^{-K_{\lambda_0}/2}  C_\delta^{-K_{\lambda_0} } \vn_n^{K_{\lambda_0}},
\EQNY
for some $c_1, C_2, C_3>0.$
Thus,
\BQNY
&&\log \Pi(B_n(\lambda_0,\vn_n)) \\
&&\gtrsim \log C_3-c_1 K_{\lambda_0}^2 - K_{\lambda_0}\log(np)+\log C_2 K_{\lambda_0} + \log \delta_{0,1} K_{\lambda_0}(\alpha-1) -\beta \delta_1 K_{\lambda_0} \\
&&\ \ -\frac{1}{2}\log (K_{\lambda_0}/2+e^2/(2\pi)) -\frac{1}{2}K_{\lambda_0} \log (K_{\lambda_0})- \log C_\delta K_{\lambda_0}  +\log \vn_n K_{\lambda_0}.
\EQNY
Further, we know that
\BQNY
&&\vn_n=n^{-1/2} \sqrt{K_{\lambda_0} \log^{2\beta}(n/K_{\lambda_0})}, \\  
&&\log\vn_n=-\frac{1}{2}\log n +\frac{1}{2} \log(K_{\lambda_0} \log^{2\beta}(n/K_{\lambda_0})),\\
&&n \vn_n^2= K_{\lambda_0} \log^{2\beta}(n/K_{\lambda_0}).
\EQNY Therefore, by the assumptions on $\delta_0, \delta_1, K_{\lambda_0}$, we conclude the condition C2 holds with some $c>0$ large enough.

{\bf Proof of C3:} It follows from \eqref{eq:p_K_upp} that
$$
\Pi(\mathcal F \setminus \mathcal G_n)\le  \pk{K>k_n}\lesssim 
e^{-2a_0 (k_n-1)\log (2k_n-1)},
$$
which  ensures C3  for large enough chosen $C_k$ for $k_n= \lfloor C_k n\vn_n^2/\log (n/K_{\lambda_0})\rfloor$.

} 

\section{Further results and proofs for the random-design models} \label{Sec_Pro_RD}

Note that in this case, the semimetric $\norm{\lambda-\lambda_0}_{1,n}$ is random and therefore Theorem \ref{Thm:M} cannot be applied directly. Alternatively, we will apply a conditional counterpart of Theorem \ref{Thm:M} presented in Lemma \ref{Lem:M-C}, following an idea  of \cite{giordano2026nonparametric}. 
To this end, since
\BQNY
&& K(q_{\lambda_0 }, q_{\lambda })= 
\int q_{\lambda_0 } \log\LT(\frac{q_{\lambda_0 }}{q_{\lambda}}\RT) d\mu= \int K(p_{\lambda_0(\vk x)v}, p_{\lambda(\vk x) v}) dG(\vk x, v), \\
&& V_2(q_{\lambda_0 }, q_{\lambda })= 
\int q_{\lambda_0 } \log^2\LT(\frac{q_{\lambda_0 }}{q_{\lambda}}\RT) d\mu=  \int V_2(p_{\lambda_0(\vk x)v}, p_{\lambda(\vk x) v}) dG(\vk x, v),
\EQNY
we consider, by Remarks \ref{Rem:CC}(b), 
the following set, with $c_0, c_2>0$,
\BQN\label{eq:BG-0}
 \widetilde B_{n,2}(\lambda_0, \vn )= \LT\{ \lambda\in \mathcal G:  K(q_{\lambda_0 }, q_{\lambda }) \le c_0\kan \vn^2,   V_{2}  (q_{\lambda_0 }, q_{\lambda })\le  c_2\kan  \vn^2 \RT\},
 \EQN
where $\mathcal G$ is a function space (including the one defined in \lp{regular grid setting and continuum setting} as special cases) with a prior $\Pi_n(\cdot)$.
\BEL \label{Lem:M-C}
Consider the random semimetric $\abs{\abs{\lambda-\lambda_0}}_{1,n}$ on $\mathcal G$ for which there exist a universal constant $\xi\in(0,1)$, a sequence $\mathcal G_n\subset \mathcal G$ and positive sequences $\kan$, $\vn_n$, with $\vn_n\to 0$ and $\kan n\vn_n^2\to\IF$,  such that the following conditions C1'-C4' hold.
 
\begin{itemize}
\item[C1':] 
For every $\vn>0$ and every $\lambda_1\in \mathcal G$ \lp{satisfying} $\abs{\abs{\lambda_1-\lambda_0}}_{1,n}>\vn$, there exists a test $\phi_{\lambda_1}$ (as a function of $( \vk X, \vk v,\vk N)$) such that
\BQNY
\pp_{\lambda_0}^{(n)} \LT(\phi_{\lambda_1} | (\vk X,\vk v)  \RT) \le  e^{-\kan  n    \vn \wedge \vn^2 },\ \ 
\sup_{\lambda: \norm{\lambda-\lambda_1}_{1,n}\le \frac{1}{4} \vn } \pp_{\lambda}^{(n)}\LT(  1- \phi_{\lambda_1}  | (\vk X,\vk v)  \RT) \le   e^{-\kan  n   \vn \wedge \vn^2},
\EQNY
where $\kan$ is  given in \eqref{eq:kappan}. 

\item[C2':]  
\BQNY
\sup_{\vn>\vn_n} \log \NN(\xi \vn/2,   \{\lambda\in \mathcal G_n: \norm{\lambda-\lambda_0}_{1,n}<2\vn\}, \norm{\cdot}_{1,n}) \lesssim \kan n \vn_n^2,
\EQNY

\item[C3':] 
\BQNY
-\log (\Pi_n( \widetilde B_{n,2}(\lambda_0,\vn_n)))  \lesssim \kan n\vn_n^2.
\EQNY 

\item[C4':] 
\BQNY 
\frac{\Pi_n(\mathcal G \setminus \mathcal G_n) }{\Pi_n( \widetilde B_{n,2}(\lambda_0,\vn_n)) }= o\LT(e^{- C\kan n \vn_n^2}\RT),  \text{\ \ for some\ } C >c_0.
\EQNY  
\end{itemize}
Then, for any large enough $M>0,$ 
\BQNY 
\Pi_n(\lambda\in \mathcal G: \norm{\lambda-\lambda_0}_{1,n} \ge M \vn_n| (\vk X, \vk v, \vk N)  ) \to 0 
\EQNY
 in $\pp_{\lambda_0}^{(n)}$-probability, as  $n\to \IF$. 
\EEL
The proof of Lemma \ref{Lem:M-C} is given in Appendix.

In both regular grid and continuum settings, in order to control the size of the model, i.e., the local entropy condition C2' in Lemma \ref{Lem:M-C}, we introduce the following concept.

\begin{definition}
    [Isomorphic partitions] Given a (random) dataset ${\vk X}=\{{\vk x}_i\}_{i=1}^n$ and two partitions ${\vk \Omega}=\{\Omega_k\}_{k=1}^K$ and $\widetilde{\vk \Omega}=\{\widetilde \Omega_l\}_{l=1}^L$  of $\mathcal{X}$ with some $K, L \in\N$. We say that the two partitions ${\bf \Omega}$ and $\widetilde{\bf \Omega}$ are isomorphic with respect to ${\vk X}$, if data in $\vk X$ will be partitioned into \lj{same groups} using either partition, 
    i.e., for any non-empty subset $\Omega_k\cap\vk{X}$, there exists some $l$ such that $\Omega_k\cap\vk{X}={\widetilde\Omega_l}\cap\vk{X}$, and vice versa.
\end{definition}

It is easy to check that, for any tree partition ${\bf \Omega}=\{\Omega_k\}_{k=1}^K$ of $\mathcal X$, there exists an $\vk X$-tree partition that is isomorphic to ${\bf \Omega}$ \lp{with respect to $\vk X$}. Indeed, an isomorphic $\vk X$-tree partition can be constructed from ${\bf \Omega}$ by first pruning all the empty nodes (after rolling the data into nodes) and then  shifting all the splitting values of $\bf \Omega$ to the nearest data coordinate without changing the partition of the data. 
\begin{example}
 Consider a simple example where $d=1$ and the dataset $\vk X = \{1/5, 2/5, 3/5, 4/5\}\subset[0,1]$. It is easy to check that, with respect to this $\vk X$, the following tree partitions are isomorphic:
 \BQNY
&&\vk{\Omega}_1=\{[0,2/5], (2/5,1]\}, \ \ \vk{\Omega}_2= \{[0,1/2], (1/2,1]\}, \\
&& \vk{\Omega}_3=\{[0,1/10], (1/10, 1/2], (1/2,9/10], (9/10,1]\},
 \EQNY
 where $\vk{\Omega}_1$ is an $\vk X$-tree partition which can be obtained by shifting the splitting value $1/2$ to $2/5$ for $\vk{\Omega}_2$ and by first pruning the tree at $1/10$ and $9/10$, respectively, and then shifting the splitting value $1/2$ to $2/5$ for $\vk \Omega_3$.
\end{example}

Denote $\vk{T}_K$ as a family of tree partitions of $\mathcal{X}$ with $K$ terminal nodes and $\Delta(\vk{T}_K,\vk{X})$ as the number of different isomorphic classes of tree partitions  with $K$ terminal nodes with respect to $\vk X$. Furthermore, denote $\mathcal{F}_{\vk{T}_K}$ to be a collection of the corresponding tree-structured functions. The following result gives an upper bound for the number $\Delta(\vk{T}_K,\vk{X})$ which holds for both $\mathcal Z$-tree partitions and flexible tree partitions.

\BEL \label{Lem:Ztr-number}
Suppose $\vk{T}_K$ is defined with either $\mathcal Z$-tree partitions or flexible tree partitions. We have
\BQNY
\Delta(\vk{T}_{K},{\vk X})\le  (npK)^K.
\EQNY
\EEL
{\bf Proof:} 
The proof follows by similar arguments as  in Lemma \ref{lem:nTK}, but it is now not dependent on the choice of splitting values. 
First, clearly, $\Delta(\vk{T}_1,{\vk X})=1 $ and $\Delta(\vk{T}_2,{\vk X})\le np$. Note that a tree partition with $K$ terminal nodes is generated from a tree partition in $\vk{T}_{K-1}$, denoted by $\mathcal{T}_{K-1}^\ast$, which belongs to one of the $\Delta(\vk{T}_{K-1},\vk X)$ isomorphic classes. From  $\mathcal{T}_{K-1}^\ast$, there will be at most $(K-1)pn$ different isomorphic classes of tree partitions with $K$ terminal nodes generated by choosing one of the $K-1$ nodes and splitting along one of the $p$ coordinates. Therefore, we have
$$\Delta(\vk{T}_{K},{\vk X})\le \Delta(\vk{T}_{K-1},{\vk X})(K-1)np,$$
and thus
$$\Delta(\vk{T}_{K},{\vk X})\le (np)^{K-1}(K-1)!< (npK)^K.$$
The proof is complete. \QED


{\bf Proof of Theorem  \ref{Thm:mainG}:}  We shall verify  conditions  C1'-C4' of Lemma \ref{Lem:M-C}.  
First, \lp{for any given realization $(\vk X, \vk v)$, using the same arguments as for 
Lemma \ref{Lem:test1} and 
the verification of C1 in Theorem \ref{Thm:2} we see  that C1' holds.} 
Secondly, C4' follows by the same arguments as C4 in Theorem \ref{Thm:2}.
Next, we focus on verifying C2'-C3'.
 For this purpose, recalling that  $\mathcal F$ is defined as in \lp{\eqref{eq:FK} using $\mathcal Z$-tree partitions,} 
  we define a sieve 
\BQNY
\mathcal F_n =\bigcup_{K=1}^{k_n}\mathcal{F}_{\vk{T}_K} =  \LT\{\lambda \in \mathcal F:  \text{ of the form } \eqref{lambda-b} \text{ with some } \mathcal Z\text{-tree partition}  \text{ having at most } k_n \text{ terminal nodes} \RT\},
\EQNY
where $k_n =\lfloor C_k\xf{\kan} n\vn_n^2/\log n\rfloor$, with 
some large $C_k$ to be determined in the verification of C4' below.

\COM{For some large $c_1>0$ (to be determined in the verification of C4' below), define
\BQNY
\mathcal G_n = \cup_{K=1}^{k_n} \LT\{\lambda\in \mathcal G(\mathcal V_K): \norm{\vk \lambda }_{\IF} < c_1 \kan n \vn_n \RT\}, 
\EQNY
where $k_n =\lfloor C_k \kan n\vn_n^2/\log n\rfloor$, with some large $C_k$ to be determined in the verification of C4' below.}

\underline{Verification of C2':} 
\COM{
Similarly to Lemma \ref{lem:nTK}, we have
\BQN \label{eq:DVK2}
\Delta(\mathcal V_K)\le (K-1)! (p b_n^{1/p})^{K-1}.
\EQN

First note that, for any $\lambda_1, \lambda_2\in \mathcal G_{\mathcal T_K}$, a collection of tree-structured functions with a fixed tree partition $\{ \mathcal{A}_t\}_{t=1}^K\in \mathcal V_K$ generated from $\mathcal Z,$
$$
\norm{\lambda_1-\lambda_2}_{1,n} \le \norm{\vk \lambda_1 -\vk\lambda_2 }_{\IF}.
$$
We have, for any $\vn>\vn_n$, by \eqref{eq:DVK2},
\BQNY
&&\mathcal N(\xi \vn/2, \mathcal G_n \cap \{\lambda\in \mathcal G: \norm{\lambda-\lambda_0}_{1,n}<2\vn\}, \norm{\cdot}_{1,n} ) \\
&&\le \sum_{K=1}^{k_n} \sum_{\{ \mathcal{A}_t\}_{t=1}^K\in \mathcal V_K}   \mathcal N(\xi\vn/2, \{\lambda\in \mathcal G_{\mathcal T_K}: \norm{\vk \lambda }_{\IF} < c_1 \kan n \vn_n\}, \norm{\cdot}_{K, \IF} )\\
&&\le \sum_{K=1}^{k_n} (K-1)! (p b_n^{1/p})^{K-1}\LT(\frac{6c_1\kan n}{\xi}\RT)^K\\
&&\le  \LT(\frac{6c_1\kan n p b_n^{1/p}}{\xi}\RT)^{k_n+1}
\EQNY
}
Let $\mathcal{T}_K^*=\{\mathcal{A}^*_{t}\}_{t=1}^K$ be a representative $\mathcal Z$-tree partition in its isomorphic class of $\mathcal Z$-tree partitions  with $K$ terminal nodes with respect to $\vk X$. Denote  $[\mathcal{T}_K^*]$ to be a collection of $\mathcal Z$-tree partitions  with $K$ terminal nodes which are isomorphic to $\mathcal{T}_K^*$ with respect to $\vk X$, and $\mathcal{F}_{[\mathcal{T}_K^*]}$ to be a collection of the corresponding $\mathcal Z$-tree structured functions. It follows that
\BQNY
&&\quad\mathcal N\LT(\xi \vn/2, \bigcup_{K=1}^{k_n}\mathcal{F}_{\vk{T}_K} \cap \{\lambda\in \mathcal F: \norm{\lambda-\lambda_0}_{1,n}<2\vn\}, \norm{\cdot}_{1,n} \RT) \\
&&\le \sum_{K=1}^{k_n} \sum_{ [\mathcal{T}_K^*] \subseteq \vk T_K}   \mathcal N\LT(\xi\vn/2, \LT\{\lambda\in \mathcal{F}_{[\mathcal{T}_K^*]}: \norm{\lambda-\lambda_0}_{1,n}<2\vn\RT\}, \norm{\cdot}_{1,n} \RT),
\EQNY
where the second summation is taken over different isomorphic classes in $\vk T_K.$
Let $\mathcal{T}_K =\{ \mathcal{A}_{t}\}_{t=1}^K$ and $\widetilde{\mathcal T}_K =\{\widetilde{\mathcal{A}}_{t}\}_{t=1}^K$   be two isomorphic $\mathcal Z$-tree partitions in  $[\mathcal{T}_K^*]$, with corresponding $\mathcal Z$-tree structured functions denoted by $\lambda(\vk x)$ and $\widetilde{\lambda}(\vk x)$, respectively. Without loss of generality, we may assume $\mathcal{A}_{t}\cap{\vk X}=\widetilde{\mathcal{A}}_{t}\cap{\vk X}=\mathcal{A}_{t}^*\cap{\vk X}$ holds for all $t=1,2,\cdots,K^*$ (re-ranking the cell indices if needed), where $K^*(\le K)$ is the number of non-empty elements of $\{\mathcal{A}^*_{t}\cap\vk{X}\}_{t=1}^K$.
Then, we have
\BQNY
\norm{\lambda-\lambda_0}_{1,n} &=& \frac{1}{n}\sum_{i=1}^n v_i \abs{\lambda(\vk{x}_i) - \lambda_0(\vk{x}_i)}\\
&=& \frac{1}{n} \sum_{t=1}^{K^*} \sum_{\lp{i:}\vk{x}_i \in \mathcal A_t^*}v_i \abs{\lambda_t - \lambda_0(\vk{x}_i)}\\
&\ge& \frac{v_0}{n} \sum_{t=1}^{K^*} \abs{\lambda_t - \lambda_{0,t}^{\mathcal{T}_K^*}},
\EQNY
where $\lambda_{0,t}^{\mathcal{T}_K^*}=\sum_{\lp{i:}\vk{x}_i \in \mathcal A_t^*}\lambda_0(\vk{x}_i)/\abs{\mathcal A_t^*\cap \vk X}$, $t=1,\ldots, K^*$, 
which in fact is independent of representation $\mathcal{T}_K^*$. Moreover, 
$$||\lambda-\widetilde\lambda||_{1,n} = \frac{1}{n} \sum_{t=1}^{K^*}  \sum_{\lp{i:}\vk{x}_i \in \mathcal A_t^*}v_i \abs{\lambda(\vk{x}_i) - \widetilde\lambda(\vk{x}_i)}
\leq \sum_{t=1}^{K^*} \abs{\lambda_t - \widetilde\lambda_t}.$$ 
Therefore, 
\BQNY
&&\quad\mathcal N\LT(\xi\vn/2, \LT\{\lambda\in \mathcal{F}_{[\mathcal{T}_K^*]}: \norm{\lambda-\lambda_0}_{1,n}<2\vn\RT\}, \norm{\cdot}_{1,n} \RT)\\
&&\le \mathcal N\LT(\xi\vn/2, \LT\{ \vk{\lambda}\in \R_+^{K^*} : \sum_{t=1}^{K^*} \abs{\lambda_t - \lambda_{0,t}^{\mathcal T_K^* }} \le 2 v_0^{-1}n\vp\RT\}, \norm{\cdot}_{1} \RT) \le \LT(\frac{12n}{\xi  v_0}\RT)^{K^*},
\EQNY
and thus
\BQNY
&&\quad\mathcal N\LT(\xi \vn/2, \mathcal F_n  \cap \{\lambda\in \mathcal F: \norm{\lambda-\lambda_0}_{1,n}<2\vn\}, \norm{\cdot}_{1,n} \RT)\\
&&\le \sum_{K=1}^{k_n} \Delta(\vk T_K, \vk X) \LT(\frac{12n}{\xi  v_0}\RT)^{K} \le \sum_{K=1}^{k_n} \LT(\frac{12n^2 pK}{\xi  v_0}\RT)^{K} \le \LT(\frac{12n^2 p k_n}{\xi  v_0}\RT)^{k_n+1}.
\EQNY

Similarly to C2 in Theorem \ref{Thm:2}, we conclude that
condition C2' is established.

To show condition C3', we need the following analogue of Lemma \ref{Lem:RApp}. The proof is similar and thus omitted. 

\BEL\label{Lem:RApp2}
\lj{Assume $\lambda_0\in \mathcal H_p^\lp{\alpha}$}. 
For \lp{a $k$-$d$ tree  partition $\whT=\{\widehat\Omega_k\}_{k=1}^{\whK}$ generated from $\mathcal{Z}$},  we define a tree-structured   function   as $$\lambda^{\widehat{\mathcal T}}_0 (\vk x) = \sum_{t=1}^{\whK} \lambda^{\widehat{\mathcal T}}_{0,t} I_{(\vk x\in \widehat\Omega_t)}, \ \ \ \lambda^{\widehat{\mathcal T}}_{0,t}= \frac{1}{|\widehat\Omega_t|}\sum_{\lp{i:}\vk z_i \in \widehat\Omega_t}\lambda_0(\vk z_i), \ t=1,\ldots, \whK=2^{sp},$$ 
with some $s\in \N$. Then, under assumption \eqref{eq:bn1}, we have
\BQNY
\norm{\lambda_0-\lambda_0^{\whT}}_{\IF}\le \norm{\lambda_0}_{\mathcal H_p^\lp{\alpha}} 3^\lp{\alpha} p^{\lp{\alpha}/2}/ \whK^{\lp{\alpha}/p}.
\EQNY 
 
\EEL

\underline{Verification of C3':} We show that, with $c_0=2$ and $c_2=6$ in  \eqref{eq:BG-0},
\BQN \label{eq:PBc2}
\Pi_n(   \widetilde B_{2,n}(\lambda_0,\vn_n)) \ge e^{-\widetilde C \kan n\vn_n^2}
\EQN
holds for some $\widetilde C>0$. 
Choose $s^\ast$ as in \eqref{eq:C2vn} with $U=3$, and put $a_n=2^{s^\ast p}$.
Let $\lambda^{\whT}_{0,t}, t=1,\ldots,\whK(=a_n)$ be defined as in Lemma \ref{Lem:RApp2}.
Using similar arguments as in \eqref{eq:KV20}
we have, for any $\lambda\in \mathcal F_{\whT}$ satisfying $ \max_{1\le t\le a_n} |\lambda_t-\lambda^{\whT}_{0,t}|\leq 2^{-1}(\delta_0\kan)^{1/2}\vp_n$, 
\BQNY
\sup_{v\in[0,1],\vk{x}\in\mathcal{X}} K(p_{\lambda_0(\vk x)v}, p_{\lambda(\vk x)v}) 
 \le 2 \kan\vp_n^2,  \ \
\sup_{v\in[0,1],\vk{x}\in\mathcal{X}} V_{2,0}(p_{\lambda_0(\vk x)v}, p_{\lambda(\vk x)v})  \le 4  \kan\vp_n^2.
\EQNY
Thus, 
\BQNY
K(q_{\lambda_0 }, q_{\lambda })
 \le 2 \kan\vp_n^2,  
\EQNY
and, 
for sufficiently large $n$ such that $2\kappa_n\vp_n^2\le1$, 
\BQNY
V_{2}(q_{\lambda_0}, q_{\lambda}) &=& \int V_{2,0}(p_{\lambda_0(\vk{x})v},p_{\lambda(\vk{x})v})dG(\vk{x},v) + 
\int K^2(p_{\lambda_0(\vk{x})v},p_{\lambda(\vk{x})v})dG(\vk{x},v)\\
&\le& \int V_{2,0}(p_{\lambda_0(\vk{x})v},p_{\lambda(\vk{x})v})dG(\vk{x},v) + 
\int K(p_{\lambda_0(\vk{x})v},p_{\lambda(\vk{x})v})dG(\vk{x},v)\\
&\le& 6\kan\vp_n^2.
\EQNY

\COM{ 
\BQNY
&&K(q_{\lambda_0 }, q_{\lambda })
\le \tilde\delta_0^{-1} \norm{\lambda-\lambda_0}_{\IF}^2 \le \kan\vp_n^2,  \\
&& V_{2}(q_{\lambda_0 }, q_{\lambda })\le 2 \tilde \delta_0^{-1} \norm{\lambda-\lambda_0}_{\IF}^2 \le 2 \kan\vp_n^2.
\EQNY
} 
Therefore,
\BQN
 &&\Pi_n(\widetilde B_{n,2}(\lambda_0,\vp_n))\nonumber\\ 
&& \ge
\Pi_n\biggl(\lambda\in \mathcal F_{\whT}:  K(q_{\lambda_0 }, q_{\lambda }) \le 2\kan \vn_n^2,   V_{2}  (q_{\lambda_0 }, q_{\lambda })\le  6\kan  \vn_n^2,
\max_{1\le t\le a_n} |\lambda_t-\lambda^{\whT}_{0,t}|\leq 2^{-1}(\delta_0\kan)^{1/2}\vp_n\biggr)\nonumber \\
&&\ge \Pi_n(\whT) \Pi_n\LT(\vk\lambda\in \R_+^{ a_n}:\max_{1\le t\le  a_n} |\lambda_t-\lambda^{\whT}_{0,t}| \leq 2^{-1}(\delta_0\kan)^{1/2}\vp_n \Big{|} \whT\RT). \label{eq:PIB} 
\EQN 
Further, using similar arguments as for Lemma \ref{Lem:k-d-lower} with the sample size $n$ on the right-hand of \eqref{eq:Pin-T-0} replaced by $b_n^{1/p}$, we can show that \eqref{eq:PinT1} holds for the $k$-$d$ tree \lp{partition} generated from $\mathcal Z$, under conditions \eqref{eq:bn2} and
\eqref{eq:Ass3} (used to satisfy $\whK\lesssim\kappa_nn\vp_n^2/\log n$ as in \eqref{eq:ann} with $U=3$).
This, together with \eqref{eq:PinC}, yields \eqref{eq:PBc2} for some large enough $\widetilde C>0$. The proof is complete. 
\QED 
\COM{
\underline{Verification of C4':} By definition of $\mathcal F_n$ and a similar result as \eqref{eq:p_K_upp}, we have
\BQNY
\Pi_n(\mathcal F \setminus \mathcal F_n)\le \Pi_n(K>k_n)\lp{\le } 
e^{-2a_0 (k_n-1)\log (2k_n-1)}.
\EQNY
Therefore, C4' is established by choosing 
a large enough $C_k$ for $k_n= \lfloor C_k \kan n\vn_n^2/\log n\rfloor$ satisfying $2a_0 C_k>\widetilde C+2$ (see \eqref{eq:PBc2}). The proof is complete.}

\COM{ 
Note that assuming $p$ deos not depend on $n$, and general distribution for $\lambda$ such that
\BQNY
\log \Pi(\lambda>x)\lesssim - x^\eta, \ \ \ x\to\IF
\EQNY
with $\eta>p/(\lp{\alpha}+p)$, we have 
\BQNY
\log \Pi(\lambda_1>c_1 \kan n \vn_n) \lesssim - c_1^\eta\kan n \vn_n^2, \ \ \ n\to\IF.
\EQNY
This may be useful later on.} 


\COM{ 
Let $\Psi$ be a $p$-dimensional hyper-rectangle box in $\mathcal{X}$, we denote by $[\Psi]_j$ the $j$-th projection mapping of $\Psi$. The length, interior, infimum and supremun of an interval $I\subseteq\R$ is denoted by ${\texttt{len}(I)}$, $\texttt{int}(I)$, $\texttt{inf}(I)$ and $\texttt{sup}(I)$, respectively.

\COM{
Two tree partitions $\{\mathcal{A}_t\}_{t=1}^K$ and $\{\mathcal{\widetilde A}_t\}_{t=1}^K$ are isomorphism with respect to dataset $\bf X=\{\vk x_i\}_{i=1}^n$, if at every splitting box $\Psi$, choose the same coordinate $j$, and then make the splits from the same sub-interval $(x_{j,(k)},x_{j,(k+1)})$, where $x_{j,(k)}$'s are re-arranging order of $[\mathcal{X}]_j\bigcap \texttt{int}([\Psi]_j)$.
}

For any fixed $K$ and given dataset ${\vk X}=\{\vk x_i\}_{i=1}^n$, let $\vk{\mathcal{A}}=\{\mathcal{A}_{t}\}_{t=1}^K$ be a tree partition with $K$ terminal nodes, we show that there exists a 
${\vk X}$-tree partition (splits occur only along coordinates in ${\vk X}$) $\vk{\widetilde{\mathcal{A}}}=\{\widetilde{\mathcal{A}}_{t}\}_{t=1}^{\widetilde K}$, which is isomorphic with $\vk{\mathcal{A}}$. Suppose a split occurs at an internal node $\Psi$ of $\vk{\mathcal{A}}$, the coordinate $j$ and some corresponding $u\in [\Psi]_j$ are chosen to make the split. A similar procedure, such as the corresponding split node $\widetilde{\Psi}$ and the same coordinate $j$, are chosen for the resulting tree partition $\vk{\widetilde{\mathcal{A}}}$, except changing the splitting point $\tilde u$ as follows. Let $m$ be the cardinality of sequence $\{{\bf x}_{ij}\}_{i=1}^n\bigcap [\Psi]_j$.
\begin{itemize}
\item[i)] If $m=0$, there is no split for node $\widetilde{\Psi}$.
\item[ii)] If $m>0$, rearrange the sequence such that ${\vk x}_{(1),j}< {\vk x}_{(2),j}<\cdots<{\vk x}_{(m),j}$.
Then choose $\tilde u= {\vk x}_{(m),j}$ if $u\geq{\vk x}_{(m),j}$, choose $\tilde u= {\vk x}_{(k),j}$ if $u\in [{\vk x}_{(k),j},{\vk x}_{(k+1),j})$ for some positive integer $k<m$, choose ${\tilde u}= {\vk x}_{(m),j}$ if $u<{\vk x}_{(1),j}$ but swap the left and right order of the generating child nodes.
\end{itemize}
\begin{remark}
a)  The ${\vk X}$-tree partition generated above is not the same as Definition 6 of \cite{jeong2023art}, where the split-point is chosen from $\mathrm{int}([\Psi]_j)$, nor the same as the valid tree partition in Definition 1, since the split-point $\tilde u= {\vk x}_{(m),j}$ in case ii) results that the right order of the child node has no point in ${\vk X}$. \\
b) Every internal node and terminal node of the tree partition $\vk{\mathcal{A}}$ includes the same points in ${\vk X}$ with the corresponding position node (if exists) of ${\vk X}$-tree partition $\vk{\widetilde{\mathcal{A}}}$.\\
c) Due to case i), the number of terminal nodes of  $\vk{\widetilde{\mathcal{A}}}$ is not greater than that of $\vk{\mathcal{A}}$, i.e., $\widetilde K \le K$.
\end{remark}
and $\Delta(\widetilde{\mathcal{T}}_K)$ as the number of ${\vk X}$-tree partitions of $\mathcal{X}$ with $K$ terminal nodes.
By a similar argument as used in Lemma \ref{lem:nTK}, we have
\BQNY
\Delta(\mathcal{T}_K,{\vk X}) 
\leq \sum_{k=1}^K \Delta(\widetilde{\mathcal{T}}_k) 
\leq \sum_{k=1}^K (np)^{k-1}(k-1)! < (npK)^{K}.
\EQNY
In fact, to get an upper bound for $\Delta(\mathcal{T}_K,\vk X)$, there is no need to construct a ${\vk X}$-tree partition $\vk{\widetilde{\mathcal{A}}}$ as above.
} 

Next, we introduce some new concepts and derive some key results for the proof of Theorem \ref{Thm:mainFR}.
Let $j$ be a positive integer, we define 
\BQNY 
j|_p
 :=  \left\{
\begin{array}{ll}
p, &  \mbox{if\, $p|j$,}\\[0.1cm]
j \bmod p, & \mbox{if\, $p\nmid j$.}\\[0.1cm]
\end{array}
\right.
\EQNY


\begin{definition}
    [Asymptotic $k$-$d$ tree partition] 
  For any $s\in\N$, an  asymptotic $k$-$d$ tree partition of $\mathcal{X}$ with $2^{sp}$ terminal nodes  can be obtained as follows. Starting from the root node (with depth $d=0$), we choose the first axis as the splitting coordinate and randomly select a splitting point from the middle $1/2$ of $[\mathcal X]_1$, i.e., 
   some point in the interval $\left(1/4, 3/4\right)$. Next, for each node with depth $d$ ($d=1,2,\cdots,sp-1$), choose the same axis $(d+1)|_p$ as the splitting coordinate, and randomly select a splitting point from the middle $1/2^{\lceil (d+1)/p\rceil}$ of the $(d+1)|_p$-th projection mapping of  that node.
\end{definition}
\BEL\label{kdtreelem}
For any $s\in\N$, let $\widehat{\vk T}_{s}$ be the collection of all asymptotic $k$-$d$ tree partitions of $\mathcal{X}$ with $\widehat{K}(=2^{sp})$ terminal nodes, we have the following conclusions.
\begin{itemize}
    \item[(i).] Any tree partition $\widehat{\mathcal T} \in \widehat{\vk T}_{s}$ is \lp{$e$-regular in the sense of Definition \ref{Def:RegD}, i.e., $\widehat{\mathcal T}$ satisfies \eqref{eq:OmegaU} with $U=e$.}
    \item[(ii).]
    Let $\Pi(\cdot)$ be a prior described in Assumption \ref{Ass:prior1-2}. Then,
    \BQNY 
    \Pi\LT(\widehat{\vk T}_{s}\RT)\ge \left(\frac{a\gamma^{sp}(1-a\gamma^{sp})}{ 2^{s} p}\right)^{\whK}.
    \EQNY
    \item[(iii).] \lj{Assume $\lambda_0\in\mathcal{H}^{\lp{\alpha}}_p$.} For any asymptotic $k$-$d$ tree partition $\mathcal{\widehat T}=
    \{\mathcal{\widehat A}_{t}\}_{t=1}^{\widehat{K}}$ in $\widehat{\vk T}_{s}$, we have
    \BQNY 
    \norm{\lambda_0-\lambda_0^{\widehat{\mathcal T}}}_{\infty} \leq \norm{\lambda_0}_{\mathcal{H}^{\lp{\alpha}}_p} \left(e\sqrt{p}2^{-s}\right)^\lp{\alpha},
    \EQNY
    where the tree-structured step function $\lambda_0^{\widehat{\mathcal T}}$ is defined as
    $$\lambda_0^{\widehat{\mathcal T}}(\vk x)=\sum_{t=1}^{\widehat{K}} \lambda_{0,t}^{\widehat{\mathcal T}} I_{(\vk x\in \widehat{\mathcal A}_t)},\qquad \lambda_{0,t}^{\widehat{\mathcal T}}=\frac{1}{\text{Vol}(\widehat{\mathcal A}_t)}\int_{\widehat{\mathcal A}_t} \lambda_0(\vk x)d{\vk x},\quad t=1,2,\cdots, \widehat{K},$$
    with Vol$(\cdot)$ denoting the \lp{volume of the rectangular cell.}
\end{itemize}
\EEL
\textbf{Proof:} (i). By the definition of asymptotic $k$-$d$ tree partition, it is easy to see that, in the $k$-th round of split, for each coordinate direction, the child node keeps at most $2^{-1}+2^{-k-1}$ percent of the length from its parent node. Therefore, after $s$ rounds of splits, for each terminal node, the length in every coordinate direction is less than 
$$\Pi_{k=1}^s(2^{-1}+2^{-k-1})=2^{-s}e^{\sum_{k=1}^s\ln(1+2^{-k})}\le 2^{-s} e .$$
(ii). We also see that, in the $k$-th round of split, there are $2^{(k-1)p}+2^{(k-1)p+1}+\cdots+2^{kp-1}$ splits in total, and every split occurs at some point in the middle $2^{-k}$ of the corresponding projection mapping. Thus, for the given tree prior, we have
\BQNY\label{pp-kd-low}
\Pi\LT(\widehat{\vk T}_{s}\RT)&\ge& 
(1-a\gamma^{sp})^{\whK} \prod_{d=0}^{sp-1}(a\gamma^d)^{2^d}
\left(\frac{1}{p}\right)^{\whK-1}
\prod_{k=1}^s \left(\frac{1}{2^k}\right)^{2^{(k-1)p}(2^p-1)}\\
&\ge& (1-a\gamma^{sp})^{\whK}(a\gamma^{sp}p^{-1})^{\whK-1}
\left(\frac{1}{2}\right)^{(2^p-1)\sum_{k=1}^s k 2^{(k-1)p}}\\
&=& (1-a\gamma^{sp})^{\whK}(a\gamma^{sp}p^{-1})^{\whK-1}
\left(\frac{1}{2}\right)^{s 2^{sp}-\frac{2^{sp}-1}{2^p-1}}\\
&\ge& \left(\frac{a\gamma^{sp}(1-a\gamma^{sp})}{ 2^{s} p}\right)^{\whK}.
\EQNY
(iii). For any $\vk{x}\in\mathcal{X}$, there exists some $t\in\{1,2,\cdots,\widehat{K}\}$ such that $\vk{x}\in\widehat{\mathcal{A}}_t$. Then, by H\"older continuity and regularity in (i), we have
\BQNY
\abs{\lambda_0(\vk{x})-\lambda_0^{\widehat{\mathcal T}}(\vk{x})}
&=& \abs{\lambda_0(\vk{x})- \lambda_{0,t}^{\widehat{\mathcal T}} }\\
&=& \abs{\lambda_0(\vk{x})- \frac{1}{\mathrm{Vol}(\widehat{\mathcal A}_t)}\int_{\widehat{\mathcal A}_t} \lambda_0(\vk x')d{\vk x'} }\\
&\le& \frac{1}{\mathrm{Vol}(\widehat{\mathcal A}_t)} \int_{\widehat{\mathcal A}_t} \abs{\lambda_0(\vk{x}) - \lambda_0(\vk x') } d{\vk x'} \\
&\leq& \norm{\lambda_0}_{\mathcal{H}^{\lp{\alpha}}_p} \left(e\sqrt{p}2^{-s}\right)^{\lp{\alpha}}.
\EQNY
The claim follows by the arbitrariness of $\vk x$. The proof is complete. 
\QED

{\bf Proof of Theorem \ref{Thm:mainFR}:} The proof is similar to that of Theorem  \ref{Thm:mainG} by verifying conditions  C1'-C4' of Lemma \ref{Lem:M-C}. It is easily seen that C1'-C2' and C4' can be verified using the same arguments as in the proof of Theorem \ref{Thm:mainG}. It remains to verify C3'.  Choose $s^\ast$ as in \eqref{eq:C2vn} with $U=e$, and put $a_n=2^{s^\ast p}$.
For any $ \whT\in \widehat{\vk T}_{s^*}$, let $\lambda^{\whT}_{0,t}, t=1,\ldots,\whK(=a_n)$ be defined as in Lemma \ref{kdtreelem} (iii). As shown in the verification of C3' of Theorem  \ref{Thm:mainG},  we have, for any $\lambda\in \mathcal F_{\whT}$ satisfying $ \max_{1\le t\le  a_n} |\lambda_t-\lambda^{\whT}_{0,t}|\leq 2^{-1}(\delta_0\kan)^{1/2}\vp_n$,
\BQNY
K(q_{\lambda_0 }, q_{\lambda })
 \le 2 \kan\vp_n^2,  \ \  V_{2}(q_{\lambda_0}, q_{\lambda})  \le 6 \kan\vp_n^2.
\EQNY
Therefore,
\COM{
\BQNY
&& \Pi(\widetilde B_{n,2}(\lambda_0,\vp_n)) 
\ge
\Pi\biggl(\lambda\in \mathcal F_{\widehat{\vk T}_{s^*}}:  K(q_{\lambda_0 }, q_{\lambda }) \le 2\kan \vn_n^2,   V_{2}  (q_{\lambda_0 }, q_{\lambda })\le  6\kan  \vn_n^2\biggr)\\
&&\ge \int_{ \widehat{\vk T}_{s^*}}
\Pi\biggl(\lambda\in \mathcal F_{\vk {\mathcal T}}:  K(q_{\lambda_0 }, q_{\lambda }) \le 2 \kan \vn_n^2,   V_{2}  (q_{\lambda_0 }, q_{\lambda })\le  6\kan  \vn_n^2, \max_{1\le t\le  a_n} |\lambda_t-\lambda^{\whT}_{0,t}|\leq 2^{-1}(\delta_0\kan)^{1/2}\vp_n\Big{|} \vk{\mathcal T}=\whT\biggr)d\Pi(\whT) \\
&&\ge \int_{ \lp{\widehat{\vk T}_{s^*}}}\Pi\LT(\vk\lambda\in \R_+^{a_n}:\max_{1\le t\le a_n} |\lambda_t-\lambda^{\whT}_{0,t}| \leq 2^{-1}(\delta_0\kan)^{1/2}\vp_n \Big{|} \vk{\mathcal T}=\whT\RT) d\Pi(\whT). 
\EQNY
Further, noting that Lemma \ref{kdtreelem} (ii) gives 
 \BQNY
-\log\LT(\Pi\LT(\vk{\mathcal T}\in \widehat{\vk T}_{s}\RT)\RT) \lesssim \whK(1 + \log\whK + \log p)
\lesssim \kan n\vn_n^2,
\EQNY
where the last asymptotics follows from 
$\whK \lesssim \kan n \vn_n^2/\log n$ which is valid due to \lj{assumption  
\eqref{eq:Ass3}, see Remarks \ref{Rem:M1}(c).}
Consequently, similarly to the proof for \eqref{eq:PBc}, we conclude that C3' is verified. The proof is complete. 
}
\BQNY
&&\!\! \!\!\!\!\! \Pi(\widetilde B_{n,2}(\lambda_0,\vp_n))
\ge
\Pi\biggl(\lambda\in \mathcal F_{\widehat{\vk T}_{s^*}}:  K(q_{\lambda_0 }, q_{\lambda }) \le 2\kan \vn_n^2,   V_{2}  (q_{\lambda_0 }, q_{\lambda })\le  6\kan  \vn_n^2\biggr)\\
&&\!\! \!\!\!\!\!\ge \int_{ \widehat{\vk T}_{s^*}}
\Pi\biggl(\lambda\in \mathcal F_{\whT}:  K(q_{\lambda_0 }, q_{\lambda }) \le 2 \kan \vn_n^2,   V_{2}  (q_{\lambda_0 }, q_{\lambda })\le  6\kan  \vn_n^2, \max_{1\le t\le  a_n} |\lambda_t-\lambda^{\whT}_{0,t}|\leq 2^{-1}(\delta_0\kan)^{1/2}\vp_n\Big{|} \whT\biggr)d\Pi(\whT) \\
&&\!\! \!\!\!\!\!\ge \int_{ \lp{\widehat{\vk T}_{s^*}}}\Pi\LT(\vk\lambda\in \R_+^{a_n}:\max_{1\le t\le a_n} |\lambda_t-\lambda^{\whT}_{0,t}| \leq 2^{-1}(\delta_0\kan)^{1/2}\vp_n \Big{|} \whT\RT) d\Pi(\whT). \\ 
&&\!\! \!\!\!\!\!\ge \Pi\LT( \widehat{\vk T}_{s^*}\RT) e^{-C^* \kan n \vn_n^2},
\EQNY
where the last inequality follows from
 \eqref{eq:PinC}. Furthermore, Lemma \ref{kdtreelem} (ii) gives
 \BQNY
-\log\LT(\Pi\LT( \widehat{\vk T}_{s^*}\RT)\RT) \lesssim \whK(1 + \log\whK + \log p)
\lesssim \kan n\vn_n^2,
\EQNY
where in the last asymptotic inequality we used \eqref{eq:ann}
which is guaranteed by \lj{assumption  
\eqref{eq:Ass3}, see Remarks \ref{Rem:M1}(c).}
Consequently, 
 C3' is verified. The proof is complete. \QED


\appendix

\section{Additional results and proofs} \label{Sec_App}
This appendix includes a general theory on posterior concentration and the proof of Lemma \ref{Lem:M-C}.
\subsection{A theory on posterior concentration}
Suppose observations $\vk Y^{(n)}=(Y_1, \ldots, Y_n)$ are from a measurable space $(\mathcal Y^{(n)}, \mathcal A^{(n)})$. The law of this random vector is assumed to belong to a statistical model 
\BQNY
\{ P^{(n)}_\theta, \theta\in  \Theta\},
\EQNY
where $\Theta$ is a parameter set. 
We put a prior distribution $\Pi_n$ on the measurable parameter space $(\Theta,\mathcal B)$, with $\mathcal B$ a $\sigma$-filed on $\Theta$, to quantify the uncertainty of the parameter. For each $n\in \mathbb N$ and $\theta\in \Theta$, we assume $ P^{(n)}_\theta$ admits a density $p^{(n)}_\theta$ relative to a $\sigma$-finite measure $\mu^{(n)}$. Further, assume that $(y^{(n)}, \theta)\mapsto p^{(n)}_\theta(y^{(n)})$ is jointly measurable relative to $\mathcal A^{(n)}\times\mathcal B$. By Bayes' theorem, we have the posterior distribution
\BQNY
\Pi_n(B| \vk Y^{(n)})=\frac{\int_{B} p^{(n)}_\theta(\vk Y^{(n)}) d\Pi_n(\theta)}{\int_{\Theta} p^{(n)}_\theta(\vk Y^{(n)}) d\Pi_n(\theta)}, \ \ B\in \mathcal B,
\EQNY
under the mild assumption that the above denominator is positive almost surely under $P^{(n)}_{\theta_0}$, the true unknown distribution that has generated the data. An interpretation is that the posterior quantifies the remaining uncertainty on the parameter, once data have been observed. In the sequel, we write $E_\theta^{(n)}$ for the expectation with respect to $P_\theta^{(n)}$.

In order to be able to validate Bayesian inferential methods from the frequentist perspective, a natural requirement should be for the posterior to allocate a fair share of its mass to elements of $\Theta$ that are close to the true $\theta_0$. This motivated the study on posterior concentration; see, e.g., \cite{ghosal2000convergence, ghosal2007convergence, ghosal2017fundamentals}. The result displayed below is not the most general one, but it is tailored for our needs. Noticeably, a slightly generalized version with a relaxed condition C1 is given, where a sequence $\kan$ instead of a global constant is allowed.  A self-contained proof is also provided. 
We introduce the following notation, for any $\vn, c_0, c_k>0$ and $\kan>0,$
\BQN \label{eq:Bnk-App}
 B_{n,k}(\theta_0, \vn )=\{\theta\in \Theta: K(p^{(n)}_{\theta_0}, p^{(n)}_{\theta}) \le c_0 \kan n\vn^2, V_{k,0}(p_{\theta_0}^{(n)}, p_{\theta}^{(n)}) \le c_k (\kan n\vn^2)^{k/2} \},\ \ k>1.
\EQN 
\BT \label{Thm:M}
Let $d_n$ be a semimetric on $\Theta$ for which there exist a universal constant $\xi\in(0,1)$, a sequence $\Theta_n\subset \Theta$ and positive sequences $\kan$, $\vn_n$, with $\vn_n\to 0$ and $\kan n\vn_n^2\to\IF$,   such that the following conditions C1-C4 hold.
 
\begin{itemize}
\item[C1:]  (Existence of test) For every $\vn>0$ and every $\theta_1\in \Theta$ \lp{satisfying} $d_n(\theta_1, \theta_0)>\vn$, there exists a test $\phi_n$ such that
\BQNY 
P^{(n)}_{\theta_0} \phi_n \le e^{-\kan n   \vn \wedge \vn^2}, \ \ \ \sup_{\theta\in \Theta: d_n(\theta, \theta_1)<\xi\vn} P^{(n)}_{\theta} (1-\phi_n) \le e^{-\kan n   \vn \wedge \vn^2}.
\EQNY

\item[C2:] (Local entropy condition) 
\BQNY
\sup_{\vn>\vn_n} \log \NN(\xi \vn/2,   \{\theta\in \Theta_n: d_n(\theta, \theta_0) <2\vn\}, d_n) \lesssim \kan n \vn_n^2,
\EQNY

\item[C3:] (Sufficient prior mass near truth) 
\BQNY
-\log (\Pi_n(B_{n,2}(\theta_0,\vn_n)))  \lesssim \kan n\vn_n^2.
\EQNY 

\item[C4:] (Prior decay condition) With $c_0$ in \eqref{eq:Bnk-App},
\BQNY 
\frac{\Pi_n(\Theta \setminus \Theta_n) }{\Pi_n(B_{n,2}(\theta_0,\vn_n)) }= o\LT(e^{- C\kan n \vn_n^2}\RT),  \text{\ \ for some\ } C >c_0.
\EQNY  
\end{itemize}
Then, for any large enough $M>0,$ 
\BQN\label{eq:dM}
\Pi_n(\theta\in \Theta: d_n(\theta, \theta_0) \ge M \vn_n| \vk Y^{(n)}) \to 0 
\EQN 
 in $P_{\theta_0}^{(n)}$-probability, as  $n\to \IF$. 
\ET

\begin{remarks} \label{Rem:CC}

(a).  As in \cite{ghosal2017fundamentals}, under some relaxed condition  on $\vn_n$ ($\kan n \vn_n^2=O(1)$),  we can obtain a slightly weaker result that,  
\BQNY
\Pi_n(\theta\in \Theta: d_n(\theta, \theta_0) \ge M_n \vn_n| \vk Y^{(n)}) \to 0
\EQNY 
 in $P_{\theta_0}^{(n)}$-probability, as  $n\to \IF$, for any arbitrarily slow $M_n\to\IF$ such that $M_n\vn_n\to0.$

(b). Assume that $\{Y_i\}_{i=1}^n$ are independent observations. It follows that $p^{(n)}_{\theta} =\prod_{i=1}^n p_{\theta,i}$, with $p_{\theta,i}$ the corresponding density of $Y_i$. By the fact that (see, e.g.,  \xf{Lemma B.8 in \cite{ghosal2017fundamentals}})
\BQNY
&&K(p^{(n)}_{\theta_0}, p^{(n)}_{\theta}) = \sum_{i=1}^n K(p_{\theta_0,i}, p_{\theta,i}),\\
&& V_{2,0}(p^{(n)}_{\theta_0}, p^{(n)}_{\theta}) =  \sum_{i=1}^n V_{2,0}(p_{\theta_0,i}, p_{\theta,i})\le  \sum_{i=1}^n V_2(p_{\theta_0,i}, p_{\theta,i}),
\EQNY
we can replace  $B_{n,2}(\theta_0,\vn))$ in C3-C4 by
\BQNY
&& \widehat B_{n,2}(\theta_0, \vn )=   \LT\{\theta\in \Theta: \sum_{i=1}^n K(p_{\theta_0,i}, p_{\theta,i})\le  c_0\kan  n\vn^2, \sum_{i=1}^n V_{2,0} (p_{\theta_0,i}, p_{\theta,i})\le  c_2\kan  n\vn^2 \RT\}, \ \text{or} \\
&&\widetilde B_{n,2}(\theta_0, \vn )=   \LT\{\theta\in \Theta: \sum_{i=1}^n K(p_{\theta_0,i}, p_{\theta,i})\le  c_0\kan  n\vn^2, \sum_{i=1}^n V_2(p_{\theta_0,i}, p_{\theta,i})\le   c_2 \kan n\vn^2 \RT\}.
\EQNY
\end{remarks}

We present two lemmas which are crucial for the proof of Theorem \ref{Thm:M}. In the first lemma we  prove the existence of tests for non-convex alternative of the form $\{\theta\in \Theta: d_n(\theta, \theta_0)>j\vn\}$, this is achieved by using a convex cover and a combination of corresponding tests into a single overall test. This is essentially Lemma 9 of
\cite{ghosal2007convergence}, see also Theorem D.5 of \cite{ghosal2017fundamentals}.

\BEL \label{eq:test-nonconvex}
Let $d_n$ be a semimetric on $\Theta$ such that condition C1  of Theorem \ref{Thm:M} hold. Suppose that for some non-increasing function $\eta\mapsto N_n(\eta)$ and some $\vn_n> 0,$
\BQN\label{eq:NNv}
\mathcal N(\xi \eta/2, \{\theta\in \Theta: d_n(\theta, \theta_0)<2\eta\}, d_n)\le N_n(\eta)\ \ \ \ \text{for all \ } \eta>\vn_n. 
\EQN
Then, for every $\vn\in[\vn_n,1]$, there exists a test $\phi_n$ 
such that, for all $j\in \mathbb N$,
\BQNY
P^{(n)}_{\theta_0} \phi_n \le  
N_n(\vn)\frac{ e^{-\kan  n \vn^2}}{1-e^{-\kan n \vn^2}}, \ \ \ \sup_{\theta\in \Theta: d_n(\theta, \theta_0)>j\vn} P^{(n)}_{\theta} (1-\phi_n) \le e^{-\kan j n \vn^2}. 
\EQNY

\EEL

{\bf Proof:} For  any integer $l\ge j$, define
$$
\Theta_l=\{\theta\in \Theta: l\vn <d_n(\theta, \theta_0)\le   (l+1)\vn\}. 
$$
Denote a $\xi l\vn$-dispersed subset of $\Theta_l$ by $S_l=\{\theta_{l,1}, \theta_{l,2}, \ldots, \theta_{l,D_l}\}$ with $D_l=D(\xi l \vn, \Theta_l, d_n)$ the corresponding $\xi l \vn$-packing number. This implies that, for any $\theta\in \Theta_l$ there exists some $\theta_{l,k_0} \in S_l$ such that $d_n(\theta, \theta_{l,k_0})< \xi l \vn$. Clearly, for any $\theta_{l,k}\in S_l,$
$d_n(\theta_{l,k}, \theta_0)>l\vn.$ 
Furthermore, denote the open $d_n$-ball of radius $\xi l \vn$ centered at $\theta_{l,k}$ by $\mathcal O_{l,k}$. 
It follows that
\BQNY 
\{\theta\in \Theta: d_n(\theta, \theta_0)>j\vn\}\subseteq \cup_{l\ge j} \Theta_l \subseteq \cup_{l\ge j}\cup_{k=1} ^{D_l}\mathcal O_{l,k}.
\EQNY%
Next, we have from condition C1 that, for any $\theta_{l, k}\in S_l$, there exists a test $\phi_{n,l,k}$  such that
\BQNY 
P^{(n)}_{\theta_0} \phi_{n,l,k} \le e^{-\kan n (l\vn)\wedge (l\vn)^2 }, \ \ \ \sup_{\theta\in \mathcal O_{l,k}} P^{(n)}_{\theta} (1-\phi_{n,l,k}) \le e^{-\kan n (l\vn)\wedge (l\vn)^2 }.
\EQNY
Define $\phi_n=\sup_{l\ge j}\sup_{k=1}^{D_l} \phi_{n,l,k}$ and note that $(l\vn)\wedge (l\vn)^2\ge l\vn^2$ for any $\vn\le1$. Then
\BQNY
P^{(n)}_{\theta_0} \phi_{n} &\le& \sum_{l=1}^\IF \sum_{k=1}^{D_l} e^{-\kan n (l\vn)\wedge (l\vn)^2} 
\le  D_l \sum_{l=1}^\IF   e^{-\kan n l\vn^2} =  D_l\frac{ e^{-\kan n \vn^2}}{1-e^{-\kan n \vn^2}},
\EQNY
and, similarly, 
\BQNY
 \sup_{\theta\in \Theta: d_n(\theta, \theta_0)>j\vn} P^{(n)}_{\theta} (1-\phi_n) \le \sup_{l\ge j}\sup_{\theta\in \Theta_l} P^{(n)}_{\theta} (1-\phi_n)\le \sup_{l\ge j} e^{-\kan nl  \vn^2}\le
e^{-\kan nj  \vn^2}.
\EQNY
Thus, the claim follows from \eqref{eq:NNv} and the fact that 
$$
D_l\le \mathcal N(\xi l\vn/2, \Theta_l, d_n) \le \mathcal N(\xi l\vn/2, \{\theta\in \Theta: d_n(\theta, \theta_0)<2l\vn\}, d_n)\le  
N_n(l\vn)\le N_n(\vn).
$$

The proof is complete. \QED

The following lemma is analogous to Lemma 8.21 in \cite{ghosal2017fundamentals}. The proof follows similarly as Lemma 6.26 and Lemma 8.10 therein; see also Lemma 10 of \cite{ghosal2007convergence}. For the sake of completeness, we include a proof below. 

\BEL\label{lem:PDn}
\xf{Let $B_{n,k}(\theta_0, \vn)$ be given in \eqref{eq:Bnk-App}}. For any $D>0$  and $\vn>0$, 
we have, for any $k>1,$
\BQN\label{eq:PDn}
P^{(n)}_{\theta_0}\LT( \int \frac{p_\theta^{(n)}(\vk Y^{(n)})}{p_{\theta_0}^{(n)}(\vk Y^{(n)})}d \Pi_n(\theta) \le \Pi_{n}(B_{n,k}(\theta_0, \vn)) e^{- (c_0+D)\kan n\vn^2} \RT)\le
c_k(D\sqrt{\kan n} \vn)^{-k}.
\EQN

\EEL
{\bf Proof:} We define a normalized probability measure $\bar \Pi_n$ with a support on the set $B_{n,k}(\theta_0, \vn)$ as follows,
$$
\bar \Pi_n (\cdot) =\frac{\Pi_n(\ \cdot  \ \cap B_{n,k}(\theta_0, \vn) )}{\Pi_n(B_{n,k}(\theta_0, \vn))}.
$$
By  Jensen's inequality applied to the logarithm, we obtain 
\BQN \label{eq:Jen1}
\log\LT( \frac{\int \frac{p_\theta^{(n)}(\vk Y^{(n)})}{p_{\theta_0}^{(n)}(\vk Y^{(n)})}d \Pi_n(\theta) }{\Pi_{n}(B_{n,k}(\theta_0, \vn)) }\RT) \ge  \log  \int \frac{p_\theta^{(n)}(\vk Y^{(n)})}{p_{\theta_0}^{(n)}(\vk Y^{(n)})}d \bar\Pi_n(\theta) \ge   \int\log \frac{p_\theta^{(n)}(\vk Y^{(n)})}{p_{\theta_0}^{(n)}(\vk Y^{(n)})}d \bar\Pi_n(\theta)=:\psi(\vk Y^{(n)}).
\EQN
\COM{
We first consider the case $k=0$.  By \eqref{eq:Jen1} we can bound the left hand side of \eqref{eq:PDn} from above by 
\BQN\label{eq:Ppsi}
P^{(n)}_{\theta_0}\LT(\psi(\vk X^{(n)})< -(c_0+D)n\vn^2 \RT)\le \frac{1}{(c_0+D)n\vn^2} P^{(n)}_{\theta_0} (-\psi)_+,
\EQN
where the above inequality follows from Markov's inequality. 
By another application of Jensen's inequality, 
\BQNY
P^{(n)}_{\theta_0} (-\psi)_+ \le P^{(n)}_{\theta_0}\LT( \int\log_+ \frac{p_{\theta_0}^{(n)}}{p_{\theta}^{(n)}}d \bar\Pi_n(\theta) \RT) =\int K^+(p_{\theta_0}^{(n)}, p_{\theta}^{(n)}) d \bar\Pi_n(\theta),
\EQNY
with $K^+(p,q)$ the positive part Kullback-Leibler divergence satisfying $K^+(p,q)\le K(p,q)+\sqrt{K(p,q)/2}$ (see Lemma B.13 of \cite{ghosal2017fundamentals}). Thus, we obtain $P^{(n)}_{\theta_0} (-\psi)_+ \le c_0n\vn^2 +\sqrt{c_0n\vn^2/2}\le 2 c_0n\vn^2$, which combined with \eqref{eq:Ppsi} gives \eqref{eq:PDn} for $k=0$.

Next, we consider $k>1$.}
Note that, for any  $\theta\in B_{n,k}(\theta_0, \vn)$, we have $P^{(n)}_{\theta_0}  \psi =-\int K(p_{\theta_0}^{(n)}, p_{\theta}^{(n)}) d \bar\Pi_n(\theta)\ge -c_0\kan n\vn^2.$ This, together with \eqref{eq:Jen1}, gives the following upper bound for the left hand side of \eqref{eq:PDn},
\BQNY
P^{(n)}_{\theta_0}\LT(\psi(\vk Y^{(n)})-P^{(n)}_{\theta_0}  \psi < - D \kan n\vn^2 \RT).
\EQNY
By an application of Markov's inequality, Jensen's inequality and Fubini's theorem, we obtain further
upper bounds for the left hand side of \eqref{eq:PDn},
\BQNY
&&P^{(n)}_{\theta_0}\LT( \abs{\psi(\vk Y^{(n)})-P^{(n)}_{\theta_0}  \psi } > D \kan n\vn^2 \RT) \le \frac{1}{(D\kan n\vn^2)^k} P^{(n)}_{\theta_0}   \abs{\psi- P^{(n)}_{\theta_0}\psi }  ^k \\
&&\le \frac{1}{(D\kan n\vn^2)^k}  \int V_{k,0}(p_{\theta_0}^{(n)}, p_{\theta}^{(n)}) d \bar\Pi_n(\theta) \le \frac{c_k}{D^k(\kan n\vn^2)^{k/2}}, 
\EQNY
where the last inequality follows from the definition of $B_{n,k}(\theta_0, \vn)$. This completes the proof. \QED

{\bf Proof of Theorem \ref{Thm:M}:} To prove the convergence in $P^{(n)}_{\theta_0}$-probability, it is sufficient to prove the mean convergence of the posterior under  $P^{(n)}_{\theta_0}$, 
\BQNY 
E^{(n)}_{\theta_0}\LT( \Pi_n(\theta\in \Theta: d_n(\theta, \theta_0) \ge M  \vn_n| \vk Y^{(n)}) \RT)\to 0 
\EQNY 
for all sufficiently large $M$. 
To this end, we shall show 
\BQN\label{eq:nMn}
E^{(n)}_{\theta_0} \LT(\Pi_n(\theta\in \Theta_n: d_n(\theta, \theta_0) \ge M\vn_n| \vk Y^{(n)})\RT) \to 0 
\EQN
and
\BQN\label{eq:ThetaTheta}
E^{(n)}_{\theta_0} \LT(\Pi_n(\Theta \setminus \Theta_n| \vk Y^{(n)})\RT) \to 0.
\EQN
By C1-C2  and
Lemma \ref{eq:test-nonconvex} applied with $\vn=M\vn_n$, satisfying $1<M<1/\vn_n\to \IF$, $\Theta=\Theta_n$, \lj{$j=1$} and $N_n(\eta)\equiv e^{C_{\mathcal N} \kan n\vn_n^2}$ with some fixed $C_{\mathcal N} >0$, 
we have that there \lj{exists a  test}  $\phi_n$ such that, 
\BQN\label{eq:Ptheta}
P^{(n)}_{\theta_0} \phi_n \le e^{C_{\mathcal N} \kan n\vn_n^2}\frac{ e^{-M^2\kan  n \vn_n^2}}{1-e^{-M^2\kan  n \vn_n^2}}, \ \ \ \sup_{\theta\in \Theta_n: d_n(\theta, \theta_0)>M\vn_n} P^{(n)}_{\theta} (1-\phi_n) \le e^{-M^2 \kan  n \vn_n^2}.
\EQN
For some $D>0$ (to be determined later), we denote 
$$
A_n =\LT\{ \int \frac{p_\theta^{(n)}(\vk Y^{(n)})}{p_{\theta_0}^{(n)}(\vk Y^{(n)})}d \Pi_n(\theta) > \Pi_{n}(B_{n,2}(\theta_0, \vn_n)) e^{-(c_0+D)\kan n\vn_n^2}\RT\}.
$$
It is derived that
\BQNY
&&E^{(n)}_{\theta_0}\LT( \Pi_n(\theta\in \Theta_n: d_n(\theta, \theta_0) \ge M \vn_n| \vk Y^{(n)}) \RT)\\
&&\le E^{(n)}_{\theta_0} \LT(\Pi_n(\theta\in \Theta_n: d_n(\theta, \theta_0) \ge M \vn_n| \vk Y^{(n)}) I_{A_n^c}\RT)+ E^{(n)}_{\theta_0} \LT(\Pi_n(\theta\in \Theta_n: d_n(\theta, \theta_0) \ge M \vn_n| \vk Y^{(n)}) I_{A_n}\RT)\\
&&\le P^{(n)}_{\theta_0} (A_n^c) +P^{(n)}_{\theta_0} \phi_n+E^{(n)}_{\theta_0} \LT(\Pi_n(\theta\in \Theta_n: d_n(\theta, \theta_0) \ge M \vn_n| \vk Y^{(n)}) I_{A_n} (1-\phi_n)\RT).
\EQNY
By Lemma \ref{lem:PDn} and the assumption that $\kan n\vn_n^2\to\infty$, the first term tends to 0. Furthermore, by the first  inequality in \eqref{eq:Ptheta}, we have the second term tends to zero for any $M >\sqrt{C_{\mathcal N}}$. \xf{For the third term, by the definition of $A_n$ it is bounded above by}
\BQN\label{eq:Aphi}
&&\frac{e^{(c_0+D)\kan n\vn_n^2}}{ \Pi_{n}(B_{n,2}(\theta_0, \vn_n))}\ E^{(n)}_{\theta_0}\LT( \Pi_n(\theta\in \Theta_n: d_n(\theta, \theta_0) \ge M \vn_n| \vk Y^{(n)})  (1-\phi_n)  \int \frac{p_\theta^{(n)}(\vk Y^{(n)})}{p_{\theta_0}^{(n)}(\vk Y^{(n)})}d \Pi_n(\theta)\RT)\nonumber\\
&&= \frac{e^{(c_0+D)\kan n\vn_n^2}}{ \Pi_{n}(B_{n,2}(\theta_0, \vn_n))}\ E^{(n)}_{\theta_0}\LT( \frac{\int_{\{\theta\in \Theta_n: d_n(\theta, \theta_0) \ge M \vn_n\}} p_\theta^{(n)}(\vk Y^{(n)})d \Pi_n(\theta)}{\int  p_\theta^{(n)}(\vk Y^{(n)})d \Pi_n(\theta)}  (1-\phi_n)  \int \frac{p_\theta^{(n)}(\vk Y^{(n)})}{p_{\theta_0}^{(n)}(\vk Y^{(n)})}d \Pi_n(\theta)\RT)\nonumber\\
&&=\frac{e^{(c_0+D)\kan n\vn_n^2}}{ \Pi_{n}(B_{n,2}(\theta_0, \vn_n))}\ \int_{\{\theta\in \Theta_n: d_n(\theta, \theta_0) \ge M  \vn_n\}} P_\theta^{(n)}(1-\phi_n)d \Pi_n(\theta),
\EQN
where we used Bayes' theorem for the first equality and Fubini's theorem for the second equality. 
\xf{Moreover,} it follows from C3 that, for sufficiently large $n$, $\Pi_{n}(B_{n,2}(\theta_0, \vn_n))\ge e^{-C'\kappa_nn\vp_n^2}$ holds with some positive constant $C'$. This together with the second inequality in \eqref{eq:Ptheta} yields the following upper bound for \eqref{eq:Aphi}$$e^{-(M^2-c_0-D-C')\kappa_nn\vp_n^2},$$
which 
tends to $0$ as $n\to\IF$, for any large enough $M$.
Thus, \eqref{eq:nMn} is established. 

\xf{
Next, we prove \eqref{eq:ThetaTheta}.  
Using similar arguments as before and C4, we obtain the following upper bounds
\BQNY
E^{(n)}_{\theta_0} \LT(\Pi_n(\Theta \setminus \Theta_n| \vk Y^{(n)})\RT)&\le&
P^{(n)}_{\theta_0} (A_n^c) +\frac{e^{(c_0+D)\kan n\vn_n^2}}{ \Pi_{n}(B_{n,2}(\theta_0, \vn_n))} \Pi_n(\Theta \setminus \Theta_n)\\
&\le& c_2 D^{-2} (\kan n\vn_n^2)^{-1} +e^{(c_0+D)\kan n\vn_n^2 - C\kan n \vn_n^2},
\EQNY
which, for any chosen $D>0$ such that $c_0+D<C$, tends to $0$ as $n\to\IF$. Consequently, \eqref{eq:ThetaTheta} is valid  and  the proof is complete.
}\QED

\subsection{ Proof of Lemma \ref{Lem:M-C} }
The proof follows similarly as the proof of Theorem \ref{Thm:M}. Below we only give a skeleton highlighting the main differences.
We need to show that  
\BQN\label{eq:nMn2}
\EE^{(n)}_{\lambda_0} \LT(\Pi_n(\lambda\in \mathcal G_n: \abs{\abs{\lambda-\lambda_0}}_{1,n} \ge M \vn_n| (\vk X, \vk v, \vk N) )\RT) \to 0 
\EQN
for large $M$  and  
\BQN\label{eq:ThetaTheta2}
\EE^{(n)}_{\lambda_0} \LT(\Pi_n(\mathcal G \setminus \mathcal G_n| (\vk X, \vk v, \vk N) )\RT) \to 0.
\EQN
Fix a $D$ such that $0<D<C-c_0$. Denote
$$
A_n =\LT\{ \int \frac{p_\lambda^{(n)} (\vk X, \vk v, \vk N) }{p_{\lambda_0}^{(n)} (\vk X, \vk v, \vk N) }d \Pi_n(\lambda) > \Pi_n(\widetilde B_{n,2}(\lambda_0, \vn_n)) e^{-(c_0+D)\kan n\vn_n^2}\RT\}.
$$
It is derived that
\BQNY
&&\EE^{(n)}_{\lambda_0}\LT(\Pi_n (\lambda\in \mathcal G_n: \abs{\abs{\lambda-\lambda_0}}_{1,n} \ge M \vn_n|  (\vk X, \vk v, \vk N)  )\RT)\\
&&\le \pp^{(n)}_{\lambda_0} (A_n^c) +\pp^{(n)}_{\lambda_0}\phi_n  + \EE^{(n)}_{\lambda_0}\LT(\Pi_n (\lambda\in \mathcal G_n: \abs{\abs{\lambda-\lambda_0}}_{1,n} \ge M \vn_n|  (\vk X, \vk v, \vk N)  )    I_{A_n} (1-\phi_n)\RT).
\EQNY
Here $\pp^{(n)}_{\lambda_0} (A_n^c) \to 0$  can be established by  Lemma \ref{lem:PDn} and $\pp^{(n)}_{\lambda_0}\phi_n= \EE^{(n)}_{\lambda_0} (\pp^{(n)}_{\lambda_0}(\phi_n  |  (\vk X, \vk v) ))\to 0$ can be verified by \lj{a conditional version of} Lemma \ref{eq:test-nonconvex} with conditions C1'-C2'. 
Denote $\widetilde H_n= e^{(c_0+D)\kan n\vn_n^2}(\Pi(\widetilde B_{n,2}(\lambda_0, \vn_n)))^{-1}$.
The last term  is upper bounded by
\BQNY 
&&\widetilde H_n\cdot\ \EE^{(n)}_{\lambda_0}\LT(\Pi_n (\lambda\in \mathcal G_n: \abs{\abs{\lambda-\lambda_0}}_{1,n} \ge M\vn_n|  (\vk X, \vk v, \vk N) )    (1-\phi_n) \int \frac{p_\lambda^{(n)} (\vk X, \vk v, \vk N)}{p_{\lambda_0}^{(n)} (\vk X, \vk v, \vk N)}d \Pi_n(\lambda) \RT)\\
&&= \widetilde H_n\cdot\  \EE^{(n)}_{\lambda_0}\LT( \frac{\int_{\{\lambda\in \mathcal G_n: \abs{\abs{\lambda-\lambda_0}}_{1,n} \ge M \vn_n\}} p_\lambda^{(n)} (\vk X, \vk v, \vk N)d \Pi_n(\lambda)}{\int  p_\lambda^{(n)} (\vk X, \vk v, \vk N)d \Pi_n(\lambda)}  (1-\phi_n)  \int \frac{p_\lambda^{(n)}(\vk X, \vk v, \vk N)}{p_{\lambda_0}^{(n)}(\vk X, \vk v, \vk N)}d \Pi_n(\lambda) \RT)\nonumber\\
&&=  \widetilde H_n\cdot\  \EE^{(n)}_{\lambda_0}\LT( \int_{\{\lambda\in \mathcal G_n: \abs{\abs{\lambda-\lambda_0}}_{1,n} \ge M \vn_n\}} \frac{p_\lambda^{(n)}(\vk X, \vk v, \vk N)}{  p_{\lambda_0}^{(n)}(\vk X, \vk v, \vk N)}d \Pi_n(\lambda)  (1-\phi_n)    \RT)\nonumber\\
&&=\widetilde H_n\cdot\ \EE^{(n)}_{\lambda_0}\LT(  
 \int_{\{\lambda\in \mathcal G_n: \abs{\abs{\lambda-\lambda_0}}_{1,n} \ge M\vn_n\}} \pp_\lambda^{(n)}( 1- \phi_{n}  | (\vk X, \vk v))  d \Pi_n(\lambda) \RT).
\EQNY
The above term tends to 0 as $n\to\IF,$ by using C1', C3' and a conditional version of  Lemma \ref{eq:test-nonconvex}. Moreover, \eqref{eq:ThetaTheta2} can be proved similarly as \eqref{eq:ThetaTheta} using C4'. The proof is complete. \QED

\bigskip


\printbibliography

\end{document}